\documentclass[11pt]{article}

\usepackage[T1]{fontenc}
\usepackage[english]{babel}
\usepackage[a4paper,margin=0.8in]{geometry}
\usepackage{amsmath,amssymb,amsthm,mathtools,bm}
\usepackage{booktabs,array}
\usepackage{microtype}
\usepackage{hyperref}
\usepackage{enumitem}
\usepackage{cleveref}
\usepackage{caption}
\usepackage{float}
\usepackage{tikz}
\usetikzlibrary{arrows.meta,positioning,fit,calc,decorations.pathreplacing}
\allowdisplaybreaks
\tikzset{
	gvertex/.style={circle,fill=black,inner sep=1.8pt},
	gset/.style={draw,rounded corners=3pt,line width=.45pt},
	ggroup/.style={gset,dashed},
	gedge/.style={line width=.45pt},
	gmove/.style={-{Stealth[length=2.1mm]},dashed,line width=.65pt}
}

\hypersetup{
	hidelinks,
	pdftitle={Maximum $k$-cuts of graphs with minimum degree at least $k- 1$ and $k-1$-connected},
	pdfsubject={Maximum k-cut; Graph partition; Minimum degree},
	pdfkeywords={Maximum k-cut; Graph partition; Minimum degree}
}

\newtheorem{theorem}{Theorem}[section]
\newtheorem{lemma}[theorem]{Lemma}
\newtheorem{conjecture}[theorem]{Conjecture}

\newtheorem{claim}[theorem]{Claim}

\theoremstyle{remark}
\newtheorem{remark}[theorem]{Remark}

\crefname{theorem}{Theorem}{Theorems}
\crefname{lemma}{Lemma}{Lemmas}
\crefname{corollary}{Corollary}{Corollaries}
\crefname{conjecture}{Conjecture}{Conjectures}
\crefname{remark}{Remark}{Remarks}
\crefname{section}{Section}{Sections}

\title{Maximum $k$-cuts under minimum degree and connectivity conditions}
\author{
	Jinghua Deng\thanks{School of Data Science \& Engineering, South China Normal University, Guangdong 510631, China. Email: \texttt{Jinghua\_deng@163.com}.}
	\and
 Zhanping Yang\thanks{Center for Discrete Mathematics, Fuzhou University, Fuzhou, Fujian 350108, China. Email: \texttt{yangzp@fzu.edu.cn}.}
 \and
 Qinghou Zeng\thanks{Corresponding author. Center for Discrete Mathematics, Fuzhou University, Fuzhou, Fujian 350108, China. Research supported by the National Key R\&D Program of China (Grant No. 2023YFA1010202) and the National Natural Science Foundation of China (Grant No. 12371342). Email: \texttt{zengqh@fzu.edu.cn}.}
}
\date{}

\begin{document}
\maketitle

\begin{abstract}
For a graph $G$ and an integer $k\ge2$, let $f_k(G)$ be the maximum number of crossing edges over all $k$-partitions of $V(G)$. Bollob\'as and Scott conjectured that every $(k-1)$-connected graph $G$ with $n$ vertices and $m$ edges satisfies $f_k(G)\ge(k-1)m/k+(k-1)n/(2k)+O(1)$. We disprove this conjecture for every $k\ge4$ by constructing infinitely many $(k-1)$-connected graphs for which
\begin{equation*}
f_k(G)=\frac{k-1}{k}m+\frac{k^2+1}{2k(k+2)}n.
\end{equation*}
We also prove that, for every $k\ge4$, every connected graph $G$ with $\delta(G)\ge k-1$ satisfies
\begin{equation*}
f_k(G)\ge\frac{k-1}{k}m+\left(\sqrt2-1-\frac{1}{2k}+O(k^{-2})\right)n.
\end{equation*}
Moreover, if $G$ is $(k-1)$-connected and not complete, then
\begin{equation*}
f_k(G)\ge\frac{k-1}{k}m+\left(\sqrt2-1-\frac{2-\sqrt2}{4k}+O(k^{-2})\right)n.
\end{equation*}
Both lower bounds are asymptotically sharp.
\end{abstract}



\section{Introduction}\label{sec:intro}
Let $G$ be a simple graph with $n$ vertices and $m$ edges. For an integer $k\ge2$, a $k$-partition of $G$ is a partition $V(G)=V_1\cup\cdots\cup V_k$. We write $e(V_i)$ for the number of edges with both ends in $V_i$, and denote by $f_k(G)$ the maximum number of edges joining distinct parts. Thus
\begin{equation*}
	f_k(G)=m-\min_{V(G)=V_1\cup\cdots\cup V_k}\sum_{i=1}^k e(V_i).
\end{equation*}
A random $k$-partition gives $f_k(G)\ge (k-1)m/k$. For $k=2$, this is the classical Max-Cut problem. Edwards~\cite{Edwards1973,Edwards1975} proved that every connected graph $G$ satisfies
\begin{equation}\label{eq:f2}
	f_2(G)\ge \frac m2+\frac{\sqrt{8m+1}-1}{8},
	\qquad
	f_2(G)\ge \frac m2+\frac{n-1}{4}.
\end{equation}
Both bounds are sharp for complete graphs of odd order. A shorter proof was given by Erd\H{o}s, Gy\'arf\'as and Kohayakawa~\cite{ErdosGyarfasKohayakawa1997}. Answering a question of Erd\H{o}s~\cite{Erdos1995}, Alon \cite{Alon1996} proved that, for $m=2r^2$ with sufficiently large $r$,
\begin{equation*}
	f_2(G)\ge \frac m2+\sqrt{\frac m8}+cm^{1/4},
\end{equation*}
where $c>0$ is an absolute constant. For triangle-free graphs, Alon~\cite{Alon1996} proved $f_2(G)\ge m/2+c'm^{4/5}$, where $c'>0$. Alon and Halperin \cite{AlonHalperin1998} further obtained exact results for the maximum-cut problem in integer-weighted graphs. Under a degree restriction, Locke~\cite{Locke1982} proved $f_2(G)\ge7m/9$ for connected cubic graphs $G\not\cong K_4$, and this bound is sharp. For graphs of large girth, Alon, Bollob\'as, Krivelevich and Sudakov \cite{AlonBollobasKrivelevichSudakov2003} proved that every graph with $m$ edges and girth at least $r\ge4$ satisfies
\begin{equation*}
	f_2(G)\ge\frac m2+c_r m^{r/(r+1)}
\end{equation*}
for some $c_r>0$ and the exponent is best possible for $r=4,5$. For general $k\ge2$, Bollob\'as and Scott~\cite{BollobasScott2002MaxCut} extended the Edwards \cite{Edwards1973,Edwards1975} bound to $k$-partitions, proving
\begin{equation}\label{eq:bs-edwards-intro}
	f_k(G)\ge \frac{k-1}{k}m
	+\frac{k-1}{2k}
	\left(\sqrt{2m+\frac14}-\frac12\right)
	-\frac{(k-2)^2}{8k}.
\end{equation}
Extending Alon's \cite{Alon1996} result to $k\ge2$, Ma and Yu~\cite{MaYu2016} proved that, for $m=2r^2$ with $r$ sufficiently large,
\begin{equation*}
	f_k(G)\ge\frac{k-1}{k}m+\frac{k-1}{2k}\sqrt{2m}+c_km^{1/4}.
\end{equation*}

A related problem is judicious $k$-partitioning, which seeks to minimize $\max_{1\le i\le k}e(V_i)$. Bollob\'as and Scott~\cite{BollobasScott1993} proved that every graph admits a $k$-partition with $\max_i e(V_i)\le2m/[k(k+1)]$, a bound attained by $K_{k+1}$. They later established the sharper bound
\begin{equation}\label{eq:judicious-intro}
	\max_{1\le i\le k}e(V_i)\le
	\frac{m}{k^2}+\frac{k-1}{2k^2}
	\left(\sqrt{2m+\frac14}-\frac12\right).
\end{equation}
For $k=2$, Bollob\'as and Scott~\cite{BollobasScott1999} obtained a bipartition satisfying both \eqref{eq:bs-edwards-intro} and \eqref{eq:judicious-intro}. Bollob\'as and Scott~\cite{BollobasScott2002Problems} asked whether both bounds hold simultaneously for general $k$. Xu and Yu~\cite{XuYu2009} proved that \eqref{eq:judicious-intro} holds simultaneously with
\begin{equation*}
	e(V_1,\ldots,V_k)\ge\frac{k-1}{k}m+\frac{1}{2k}\left(\sqrt{2m+\frac14}-\frac12\right).
\end{equation*}
Xu and Yu~\cite{XuYu2011} further improved this to
\begin{equation*}
	e(V_1,\ldots,V_k)\ge\frac{k-1}{k}m+\frac{k-1}{2k}\left(\sqrt{2m+\frac14}-\frac12\right)-\frac{17k}{8},
\end{equation*}
while retaining \eqref{eq:judicious-intro}. Fan, Hou and Zeng~\cite{FanHouZeng2014} further obtained the crossing-edge bound in \eqref{eq:bs-edwards-intro}, allowing an additional $2/3$ in \eqref{eq:judicious-intro}. Bollob\'as and Scott~\cite{BollobasScott2010} also studied the relation between maximum $k$-cuts and judicious $k$-partitions.

Bollob\'as and Scott~\cite{BollobasScott2004} showed that every graph with $\Delta(G)\le r$, where $r\ge3$ is odd, admits a bipartition $V_1,V_2$ satisfying
\begin{equation*}
	\max\{e(V_1),e(V_2)\}\le\frac{r-1}{4r}m+\frac{r-1}{4},\qquad e(V_1,V_2)\ge\frac{r+1}{2r}m.
\end{equation*}
Ma, Yen and Yu~\cite{MaYenYu2010} obtained asymptotically sharp bounds for judicious partitions of graphs and hypergraphs with edges of size at most two. Ma and Yu~\cite{MaYu2016} showed that,
for $m=s^2/2$ with $s$ sufficiently large and even, there exists a bipartition satisfying $\max\{e(V_1),e(V_2)\}\le m/4+\sqrt{ m/{32}}-cm^{1/4}$, where $c>0$ is an absolute constant. Hou and Zeng~\cite{HouZeng2017} extended the $m^{1/4}$ improvement to every fixed $k\ge2$. For $m=2k^4s^2$ with $s$ sufficiently large, they obtained a $k$-partition satisfying
\begin{equation*}
	\max_{1\le i\le k}e(V_i)\le\frac{m}{k^2}+\frac{k-1}{2k^2}\sqrt{2m}-c_km^{1/4},
\end{equation*}
where $c_k>0$ depends only on $k$. For balanced bipartitions, Lee, Loh and Sudakov~\cite{LeeLohSudakov2013} proved that every graph without isolated vertices and with $\Delta(G)\le n/3+1$ admits a bisection with at least $m/2+n/6$ crossing edges. See Scott~\cite{Scott2005} for a survey of judicious partitions and related problems.

Bollob\'as and Scott~\cite{BollobasScott2002MaxCut} proved that, for every fixed $k\ge2$, if $\delta(G)\to\infty$ as $n\to\infty$, then
\begin{equation*}
	f_k(G)\ge\frac{k-1}{k}m+\frac{k-1}{2k}n+o(n).
\end{equation*}
They proposed the following conjecture.
\begin{conjecture}[\textbf{Bollob\'as and Scott} \cite{BollobasScott2002MaxCut,Scott2005}]\label{conj:BS}
Let $k\ge 2$. If $G$ is a $(k-1)$-connected graph with $n$ vertices and $m$ edges, then
\begin{equation*}
	f_k(G) \ge \frac{k-1}{k}m + \frac{k-1}{2k}n + O(1).
\end{equation*}
\end{conjecture}
Nguyen van Ngoc and Tuza~\cite{NgocTuza1993} proved that, for every integer $k\ge 3$, a connected graph $G$ with $\chi(G)>k$ satisfies
\begin{equation*}
	f_k(G)\ge\frac{k-1}{k}m+\frac{n-1}{k}+\frac{k-3}{2}.
\end{equation*}
For $k=3$ and $\chi(G)\le3$, we have $f_3(G)=m\ge 2m/3+(n-1)/3$, since $m\ge n-1$. Combining \eqref{eq:f2}, this shows that Conjecture~\ref{conj:BS} holds for $k=2,3$. In contrast, the conjecture fails for every $k\ge4$.
\begin{theorem}\label{thm:counter}
For every integer $k\ge 4$, there exist infinitely many $(k-1)$-connected graphs $G$ with $n$ vertices and $m$ edges such that
\begin{equation*}
f_k(G)=\frac{k-1}{k}m+\frac{k^2+1}{2k(k+2)}n.
\end{equation*}
\end{theorem}
For $k\ge4$, Theorem~\ref{thm:counter} disproves Conjecture~\ref{conj:BS} even with an $o(n)$ error. We next give a sharp lower bound for graphs with $\delta(G)\ge k-1$.
\begin{theorem}\label{thm:detla>=k-1}
Let $k\ge4$ and let $G$ be a connected graph with $n$ vertices and $m$ edges such that $\delta(G)\ge k-1$. Then
\begin{equation*}
f_k(G)\ge\frac{k-1}{k}m+\left(\sqrt2-1-\frac1{2k}+O(k^{-2})\right)n.
\end{equation*}
Moreover, this bound is asymptotically sharp.
\end{theorem}
Under the stronger assumption of $(k-1)$-connectivity, we obtain an improved bound for noncomplete graphs.
\begin{theorem}\label{thm:k-1connected}
Let $k\ge4$ and let $G$ be a noncomplete $(k-1)$-connected graph with $n$ vertices and $m$ edges. Then
	\begin{equation*}
	f_k(G)\ge\frac{k-1}{k}m+
	\left(\sqrt2-1-\frac{2-\sqrt2}{4k}
	+O(k^{-2})\right)n.
\end{equation*}
	Moreover, this bound is asymptotically sharp.
\end{theorem}
This paper is organized as follows. In Section~\ref{sec:Extremal constructions}, we prove Theorem~\ref{thm:counter} and construct extremal graphs for Theorems~\ref{thm:detla>=k-1} and~\ref{thm:k-1connected}. In Section~\ref{sec:1.3 1.4}, we reduce the proofs of Theorems~\ref{thm:detla>=k-1} and~\ref{thm:k-1connected} to Lemma~\ref{lem:common}. In Section~\ref{sec:Preliminary lemmas}, we establish several preliminary lemmas by considering an extremal partition and redistributing weights among vertices. Finally, in Section~\ref{sec:Proof of Lemma3.1}, we complete the proof of Lemma~\ref{lem:common}.
\section{Extremal constructions}\label{sec:Extremal constructions}
In this section, we first construct a family of $(k-1)$-connected graphs to prove Theorem~\ref{thm:counter}, which disproves the conjecture of Bollob\'as and Scott for every $k\ge4$. We then construct extremal graphs to show that the bounds in Theorems~\ref{thm:detla>=k-1} and~\ref{thm:k-1connected} are asymptotically sharp.
\subsection{Proof of Theorem~\ref{thm:counter}}\label{subsec:1.2}
\begin{lemma}\label{lem:clique}
	Let $k\ge2$ and $q\ge1$ be integers. Write $q=ak+s$, where $a\ge0$ and $0\le s<k$. Then
	\begin{equation*}\label{eq:clique}
		f_k(K_q)=\binom q2-k\binom a2-as.
	\end{equation*}
	In particular, if $k\le q\le2k-1$, then
	\begin{equation*}\label{eq:clique-small}
		f_k(K_q)=\binom q2-(q-k).
	\end{equation*}
\end{lemma}
\begin{proof}[\bf Proof]
	Consider a $k$-partition $V(K_q)=V_1\cup\cdots\cup V_k$ with $|V_i|=n_i$ for $1\le i\le k$. Then
	\begin{equation*}
		\sum_{i=1}^{k}e(V_i)=\sum_{i=1}^{k}\binom{|V_i|}{2}=\sum_{i=1}^{k}\binom{n_i}{2}.
	\end{equation*}
	If $n_i\ge n_j+2$, then moving a vertex from $V_i$ to $V_j$ gives
	\begin{equation*}
		\binom{n_i}{2}+\binom{n_j}{2}-\binom{n_i-1}{2}-\binom{n_j+1}{2}=n_i-n_j-1>0.
	\end{equation*}
	Hence, every optimal $k$-partition satisfies $|n_i-n_j|\le1$ for all $1\le i,j\le k$. Since $q=ak+s$, exactly $s$ parts have size $a+1$, and the remaining $k-s$ parts have size $a$. Hence
	\begin{equation*}
		f_k(K_q)=\binom q2-s\binom{a+1}{2}-(k-s)\binom a2=\binom q2-k\binom a2-as.
	\end{equation*}
	If $k\le q\le 2k-1$, then $a=1$ and $s=q-k$, giving $f_k(K_q)=\binom q2-(q-k)$.
\end{proof}
To construct the required $(k-1)$-connected graphs, we first establish the following lemma on regular multigraphs.
\begin{lemma}\label{lem:aux}
	For integers $h\ge 2$ and even $t\ge 4$, there exists a loopless $h$-regular multigraph $R_t$ on $t$ vertices such that
	\begin{equation*}
		e_{R_t}(X,V(R_t)\setminus X)\ge h
	\end{equation*}
	for every nonempty proper subset $X\subset V(R_t)$.
\end{lemma}
\begin{proof}[\bf Proof]
	Let $C_t$ be the cycle on vertices $\{0,1,\ldots,t-1\}$. For every nonempty proper subset $X\subset V(C_t)$, write $\overline X=V(C_t)\setminus X$. Since $C_t$ is a cycle, we have $e_{C_t}(X,\overline X)\in\{2,4,6,\ldots\}$. We consider two cases.
	\medskip
	\item \textbf{Case 1.} Suppose $h=2a$, where $a\ge1$.
	
	Let $R_t$ be obtained from $C_t$ by replacing each edge with $a$ parallel edges. For every $v\in V(R_t)$, we have $d_{R_t}(v)=2a=h$. Moreover, for every nonempty proper subset $X\subset V(R_t)$, we obtain $e_{R_t}(X,\overline X)=a\,e_{C_t}(X,\overline X)\ge2a=h$.
	\medskip
	\item \textbf{Case 2.} Suppose $h=2a+1$, where $a\ge1$.
	
	Let $R_t$ be obtained from $C_t$ by replacing each edge with $a$ parallel edges and adding the perfect matching $\left\{\{i,i+t/2\}:0\le i<t/2\right\}$. For every $v\in V(R_t)$, we obtain $d_{R_t}(v)=2a+1=h$. Let $X$ be any nonempty proper subset of $V(R_t)$. If $e_{C_t}(X,\overline X)\ge4$, then 
	\begin{equation*}
		e_{R_t}(X,\overline X)\ge a\,e_{C_t}(X,\overline X)\ge4a\ge2a+1=h.
	\end{equation*}
	If $e_{C_t}(X,\overline X)=2$, then $C_t[X]$ and $C_t[\overline X]$ are paths. By symmetry, assume $|X|\le t/2$. Since the path $C_t[X]$ has length $|X|-1<t/2$, no two vertices of $X$ are joined by an edge of the added perfect matching. Thus every matching edge incident with $X$ joins $X$ to $\overline X$. Consequently,
	\begin{equation*}
		e_{R_t}(X,\overline X)=a\,e_{C_t}(X,\overline X)+|X|=2a+|X|\ge2a+1=h.
	\end{equation*}
	In both cases, $R_t$ is loopless and satisfies the required conditions. 
\end{proof}
We extend the above construction by allowing complete graphs of different orders. Fix an integer $k\ge4$ and an even integer $t\ge4$. Let $R_t$ be the $(k-1)$-regular multigraph given by Lemma~\ref{lem:aux}, with $V(R_t)=\{u_1,\ldots,u_t\}$. For integers $q_1,\ldots,q_t\ge k-1$, let $G_t$ be obtained by replacing each vertex $u_i$ with a copy of $K_{q_i}$. In each copy, choose $k-1$ distinct vertices, one for each edge incident with $u_i$ in $R_t$, and join the corresponding chosen vertices according to the edges of $R_t$ (see Figure~\ref{fig:general-construction}).
\begin{figure}[H]
	\centering
	\begin{tikzpicture}[scale=1.05,
		every node/.style={font=\small}]
		
		\node[draw, circle, fill=black, inner sep=1.8pt,
		label=above:$u_1$] (r1) at (0,2) {};
		\node[draw, circle, fill=black, inner sep=1.8pt,
		label=above:$u_2$] (r2) at (2.2,2) {};
		\node[draw, circle, fill=black, inner sep=1.8pt,
		label=below:$u_3$] (r3) at (2.2,0) {};
		\node[draw, circle, fill=black, inner sep=1.8pt,
		label=below:$u_t$] (r4) at (0,0) {};
		
		\draw (r1) -- (r2);
		\draw[bend left=16] (r1) to (r2);
		\draw[bend right=16] (r1) to (r2);
		
		\draw (r2) -- (r3);
		\draw[bend left=16] (r2) to (r3);
		\draw[bend right=16] (r2) to (r3);
		
		\draw (r4) -- (r1);
		\draw[bend left=16] (r4) to (r1);
		\draw[bend right=16] (r4) to (r1);
		
		\draw[dashed] (r3) -- (r4);
		
		\node at (1.1,-0.9) {$R_t$};
		
		\draw[->, thick] (3.2,1) -- (4.7,1);
		\node at (3.95,1.35) {replace each vertex};
		
		\node[draw, circle, minimum size=1.5cm]
		(A) at (6.2,2) {$K_{q_1}$};
		\node[draw, circle, minimum size=1.5cm]
		(B) at (9.2,2) {$K_{q_2}$};
		\node[draw, circle, minimum size=1.5cm]
		(C) at (9.2,0) {$K_{q_3}$};
		\node[draw, circle, minimum size=1.5cm]
		(D) at (6.2,0) {$K_{q_t}$};
		
		\draw (A) -- (B);
		\draw[bend left=16] (A) to (B);
		\draw[bend right=16] (A) to (B);
		
		\draw (B) -- (C);
		\draw[bend left=16] (B) to (C);
		\draw[bend right=16] (B) to (C);
		
		\draw (D) -- (A);
		\draw[bend left=16] (D) to (A);
		\draw[bend right=16] (D) to (A);
		
		\draw[dashed] (C) -- (D);
		
		\node at (7.7,-1.0) {$G_t$};
		
	\end{tikzpicture}
	\caption{Construction of $G_t$ from the auxiliary multigraph $R_t$.}
	\label{fig:general-construction}
\end{figure}
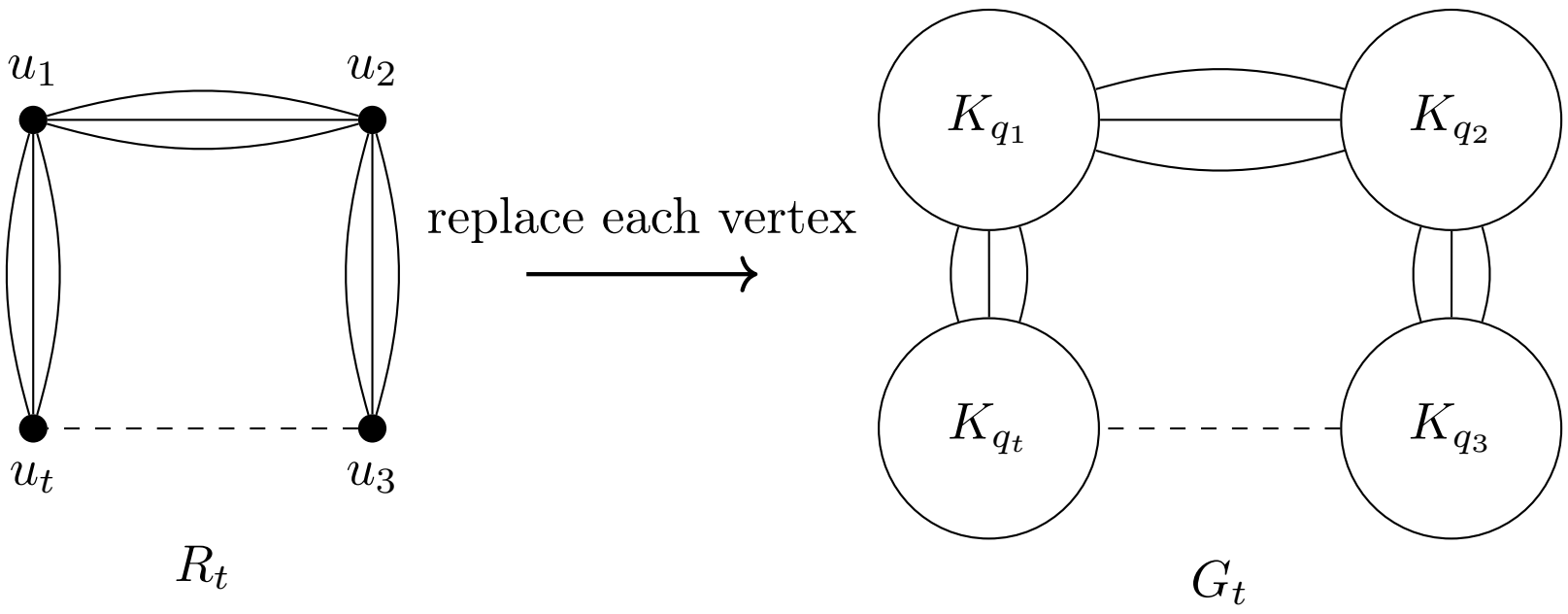
\begin{lemma}\label{lem:general-construction}
	The graph $G_t$ is $(k-1)$-connected and satisfies
	\begin{equation*}
		f_k(G_t)=\sum_{i=1}^{t}f_k(K_{q_i})+\frac{(k-1)t}{2}.
	\end{equation*}
\end{lemma}
\begin{proof}[\bf Proof]
	Let $X\subseteq V(G_t)$ with $|X|\le k-2$. Since $q_i\ge k-1$, every copy of $K_{q_i}$ remains connected and nonempty in $G_t-X$. Moreover, the edges between distinct copies form a matching, so deleting $X$ removes at most $|X|\le k-2$ such edges. By Lemma~\ref{lem:aux}, at least $k-1$
	edges must be removed to disconnect $R_t$. Hence $G_t-X$ is connected, and therefore $G_t$ is $(k-1)$-connected.
	
	Since there are exactly $(k-1)t/2$ edges between distinct copies, we have
	\begin{equation*}
		f_k(G_t)\le\sum_{i=1}^{t}f_k(K_{q_i})+\frac{(k-1)t}{2}.
	\end{equation*}
	For the reverse inequality, let $S$ be the set of all chosen vertices and put $H=G_t[S]$. In each copy, the chosen vertices induce $K_{k-1}$, and the edges between distinct copies form a matching. Thus $\Delta(H)=k-1$, and hence $H$ admits a proper $k$-coloring. Fix such a coloring. Since the $k-1$ chosen vertices in each copy receive distinct colors, we may extend this coloring
	to the remaining vertices of each $K_{q_i}$ so that every color appears either $\lfloor q_i/k\rfloor$ or $\lceil q_i/k\rceil$ times. This is possible since $q_i\ge k-1$.
	
	By Lemma~\ref{lem:clique}, each copy of $K_{q_i}$ has exactly $f_k(K_{q_i})$ crossing edges. Moreover, since the coloring is proper on $H$, all edges between distinct copies are crossing edges. Consequently,
	\begin{equation*}
		f_k(G_t)\ge\sum_{i=1}^{t}f_k(K_{q_i})+\frac{(k-1)t}{2}.
	\end{equation*}
	This completes the proof.
\end{proof}
\begin{proof}[\bf Proof of Theorem \ref{thm:counter}]
	Fix an integer $k\ge4$ and $\delta\ge k-1$. Choose an integer $a\ge1$ such that $ak+1\ge\delta$, and let $t\ge4$ be even. In the construction of $G_t$, choose $q_1=\delta+1$ and $q_2=\cdots=q_t=ak+2$. By Lemma~\ref{lem:general-construction}, $G_t$ is $(k-1)$-connected. For $v\in V(K_{\delta+1})$, we have $d_{G_t}(v)\in\{\delta,\delta+1\}$,
	with exactly $\delta-k+2\ge1$ vertices of degree $\delta$. Moreover, $d_{G_t}(v)\ge ak+1\ge\delta$ for every $v\in V(G_t)\setminus V(K_{\delta+1})$. Hence $\delta(G_t)=\delta$. By Figure \ref{fig:general-construction}, we obtain
	\begin{equation*}
		n=(t-1)(ak+2)+\delta+1,\qquad m=(t-1)\binom{ak+2}{2}+\binom{\delta+1}{2}+\frac{(k-1)t}{2}.
	\end{equation*}
	Moreover, Lemma~\ref{lem:general-construction} gives
	\begin{equation*}
		f_k(G_t)=(t-1)f_k(K_{ak+2})+f_k(K_{\delta+1})+\frac{(k-1)t}{2}.
	\end{equation*}
	Consequently,
	\begin{equation*}
		\frac{k-1}{k}m+\frac{k-1}{2k}n-f_k(G_t)=\sum_{i=1}^{t}\left(\binom{q_i}{2}-f_k(K_{q_i})-\frac{(q_i-1)(q_i-k+1)}{2k}\right).
	\end{equation*}
	By Lemma~\ref{lem:clique},
	\begin{equation*}
		\binom{ak+2}{2}-f_k(K_{ak+2})-\frac{(ak+1)((a-1)k+3)}{2k}=\frac{k-3}{2k}.
	\end{equation*}
	It follows that
	\begin{align*}
		\frac{k-1}{k}m+\frac{k-1}{2k}n-f_k(G_t)
		&=\frac{(k-3)(t-1)}{2k}+\binom{\delta+1}{2}-f_k(K_{\delta+1})-\frac{\delta(\delta-k+2)}{2k}
		\\&=\frac{k-3}{2k(ak+2)}n+O_{k,\delta}(1).
	\end{align*}
	Since $k\ge4$ and $a$ depends only on $k$ and $\delta$, we have
	\begin{equation*}
		\frac{k-1}{k}m+\frac{k-1}{2k}n-f_k(G_t)=\Omega(n).
	\end{equation*}
	As $t\to\infty$ through even integers, we have $n\to\infty$, completing the proof.
\end{proof}
\begin{remark}
	For every integer $k\ge4$ and $a\ge1$, let $G_{a,t,k}$ be the graph obtained by taking
	$q_1=\cdots=q_t=ak+2$ in $G_t$. Then $\kappa(G_{a,t,k})=k-1$ and $\delta(G_{a,t,k})=ak+1$. Moreover,
	\begin{equation*}
		\frac{k-1}{k}m+\frac{k-1}{2k}n-f_k(G_{a,t,k})=\frac{k-3}{2k(ak+2)}n.
	\end{equation*}
	Consequently, Conjecture~\ref{conj:BS} fails even under the condition $\delta(G)\ge D(k)$ for any fixed function $D(k)$. This also answers negatively the question of Bollob\'as and Scott~\cite{BollobasScott2002MaxCut} for graphs with $\delta(G)\ge k$.
\end{remark}
\subsection{Extremal graphs for Theorem~\ref{thm:k-1connected}}\label{subsec:1.4}
In the construction of $G_t$, take $q_1=\cdots=q_t=q$, where $k<q<2k$. Then $n=tq$ and $m=t\binom q2+(k-1)t/2$. By Lemmas~\ref{lem:clique} and~\ref{lem:general-construction},
\begin{equation*}
	f_k(G_t)=tf_k(K_q)+\frac{(k-1)t}{2}=m-t(q-k)=\frac{k-1}{k}m+\frac1{2k}\left(q+\frac{2k^2+k-1}{q}-2k-1\right)n.
\end{equation*}
The coefficient of $n$ is minimized precisely when $q(q-1)\le2k^2+k-1\le q(q+1)$, in which case
$q=\sqrt{2k^2+k-1}+O(1)$. Thus
\begin{align*}
\frac1{2k}\left(q+\frac{2k^2+k-1}{q}-2k-1\right)
&=\frac{2\sqrt{2k^2+k-1}-2k-1}{2k}
+\frac{(q-\sqrt{2k^2+k-1})^2}{2kq}\\
&=\sqrt2-1-\frac{2-\sqrt2}{4k}+O(k^{-2}).
\end{align*}
Thus $G_t$ is an extremal graph for Theorem~\ref{thm:k-1connected} whenever $q(q-1)\le 2k^2+k-1\le q(q+1)$.
\subsection{Extremal graphs for Theorem~\ref{thm:detla>=k-1}}\label{subsec:1.3}
\begin{figure}[H]
	\centering
	\begin{tikzpicture}[
		vertex/.style={circle,fill=black,inner sep=1.7pt},
		clique/.style={circle,draw,minimum size=12mm,inner sep=0pt},
		every node/.style={font=\small},
		line width=0.4pt
		]
		
		\node[vertex,label=below right:$v_1$] (v1) at (-2,0.8) {};
		\node[vertex,label=below left:$v_2$]  (v2) at (2,0.8) {};
		\node[vertex,label=above left:$v_3$]  (v3) at (2,-0.8) {};
		\node[vertex,label=above right:$v_t$] (vt) at (-2,-0.8) {};
		
		\draw (vt)--(v1)--(v2)--(v3);
		\draw[dashed] (v3)--(vt);
		\node at (0,0) {$C_t$};
		
		\foreach \idx/\x/\y in {
			1/-2/2.3,
			2/2/2.3,
			3/2/-2.3,
			t/-2/-2.3
		}{
			\node[clique] (L) at (\x-1,\y) {$Q_{\idx,1}$};
			\node[clique] (R) at (\x+1,\y) {$Q_{\idx,k-3}$};
			\node at (\x,\y) {$\cdots$};
			\draw (v\idx)--(L);
			\draw (v\idx)--(R);
		}
		
	\end{tikzpicture}
	\caption{An extremal graph for Theorem~\ref{thm:detla>=k-1}
		where $Q_{i,j}\cong K_q$.}
	\label{fig:extremal-min-degree}
\end{figure}
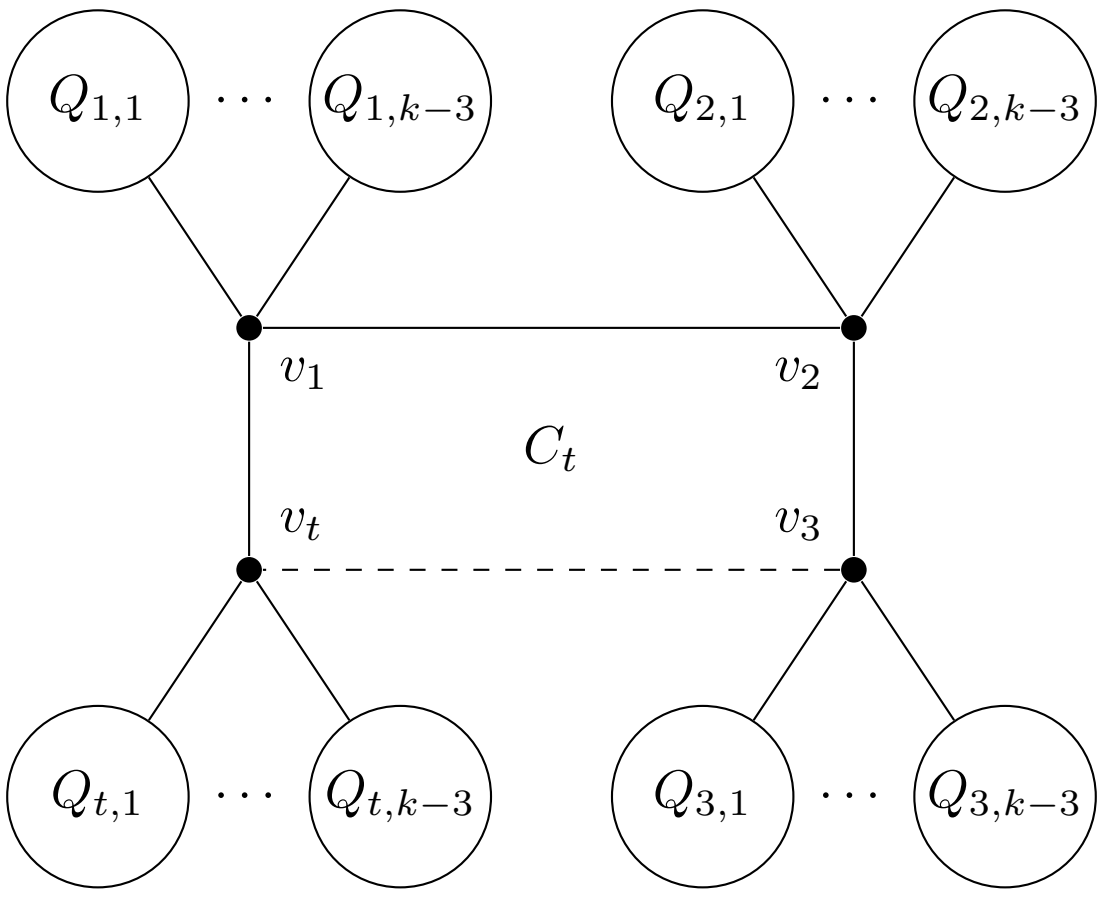

Let $k\ge4$, $t\ge3$ and $k<q<2k$ be integers. Let $G$ be obtained from the disjoint union of a cycle $C_t=v_1v_2\cdots v_tv_1$ and $t(k-3)$ copies $Q_{i,j}$ of $K_q$ by adding one edge between $v_i$ and $Q_{i,j}$ for $1\le i\le t$ and $1\le j\le k-3$ (see Figure~\ref{fig:extremal-min-degree}).
Then $G$ is connected with $\delta(G)=k-1$, $n=t((k-3)q+1)$ and $m=t(k-3)\binom q2+(k-2)t$. Since each $Q_{i,j}$ is joined to $C_t$ by a single edge, we can choose a $k$-partition of $G$ that induces an optimal
$k$-partition of each $Q_{i,j}$ and in which all edges of $C_t$ and all edges joining $C_t$ to the copies of $K_q$ are crossing edges. Thus, by Lemma~\ref{lem:clique},
\begin{align*}
f_k(G)&=t(k-3)f_k(K_q)+(k-2)t
\\&=t(k-3)\left(\binom q2-(q-k)\right)+(k-2)t
\\&=m-t(k-3)(q-k)
\\&=\frac{k-1}{k}m+\frac1{2k}\left(\frac{(k-3)(q^2+2k^2)+4k-3}{(k-3)q+1}-2k-1\right)n.
\end{align*}
The coefficient of $n$ is minimized precisely when $|(k-3)(q^2-2k^2)+2q-4k+3|\le(k-3)q+1$, in which case $q=\sqrt2k+O(1)$. Thus
\begin{align*}
\frac1{2k}\left(
\frac{(k-3)(q^2+2k^2)+4k-3}{(k-3)q+1}
-2k-1\right)
&=\sqrt2-1-\frac1{2k}
+\frac{(k-3)(q-\sqrt2k)^2+(4-2\sqrt2)k-3}
{2k((k-3)q+1)}\\
&=\sqrt2-1-\frac1{2k}+O(k^{-2}).
\end{align*}
Thus $G$ is an extremal graph for Theorem~\ref{thm:detla>=k-1} whenever $|(k-3)(q^2-2k^2)+2q-4k+3|\le(k-3)q+1$.
\section{Proofs of Theorems \ref{thm:detla>=k-1} and \ref{thm:k-1connected}}\label{sec:1.3 1.4}
In this section, we state a common lemma for graphs under minimum degree and connectivity conditions, and use it to prove Theorems~\ref{thm:detla>=k-1} and~\ref{thm:k-1connected}. The proof of this lemma is given in Sections~\ref{sec:Preliminary lemmas} and~\ref{sec:Proof of Lemma3.1}.

For an integer $k\ge4$, let
\begin{equation}\label{eq:ak}
a_k=\frac{1}{2k}\left(\min_{\substack{k<q<2k\\q\in\mathbb Z}}\frac{(k-3)(q^2+2k^2)+4k-3}{(k-3)q+1}-2k-1\right)
\end{equation}
and
\begin{equation}\label{eq:bk}
b_k=\frac{1}{2k}\left(\min_{\substack{k<q<2k\\q\in\mathbb Z}}\left(q+\frac{2k^2+k-1}{q}\right)-2k-1\right).
\end{equation}
A block of a connected graph $G$ is called an end block if it contains exactly one cut vertex of $G$. For a graph $G$, put $D_k(G)=\sum_{v\in V(G)}(k-1-d(v))_+$, where $x_+=\max\{x,0\}$.
\begin{lemma}\label{lem:common}
	Let $k\ge4$ and let $G$ be a connected noncomplete graph
	with $n$ vertices and $m$ edges.
	\begin{enumerate}[label=(\roman*),ref=\thelemma(\roman*)]
		\item\label{lem:common-i}
		If $\delta(G)\ge2$ and $G$ has no complete end block of order at least $k+1$, then
		\begin{equation*}
		f_k(G)\ge\frac{k-1}{k}m+a_kn
		-\frac{a_k-1/k}{k-3}D_k(G).
		\end{equation*}
		
		\item\label{lem:common-ii}
		If, for every $S\subseteq V(G)$ with $|S|\le k-2$, either $G-S$ is connected or none of its components is complete, then
		\begin{equation*}
		f_k(G)\ge\frac{k-1}{k}m+b_kn.
		\end{equation*}
	\end{enumerate}
\end{lemma}
We first use Lemma~\ref{lem:common} to prove Theorems~\ref{thm:detla>=k-1} and~\ref{thm:k-1connected}. The proof of Lemma~\ref{lem:common} is given in Sections~\ref{sec:Preliminary lemmas} and~\ref{sec:Proof of Lemma3.1}.
\subsection{Proof of Theorem \ref{thm:detla>=k-1}}
Put $\Phi(G)=2kf_k(G)-2(k-1)m-cn$, where $c=2ka_k$ and $\lambda=(2k-4-c)/(k-3)$. By Lemma~\ref{lem:clique} and \eqref{eq:ak}, for every integer $q$ with $k<q<2k$, we have
\begin{equation*}\label{eq:PhiKq}
\Phi(K_q)=q^2-(2k+1+c)q+2k^2\ge-\lambda, 
\end{equation*}
with equality precisely when $|(k-3)(q^2-2k^2)+2q-4k+3|\le(k-3)q+1$. Taking $q=k+2$, we obtain
\begin{equation*}
k-1-c\ge\frac{2k-5}{k+2+1/(k-3)}>0.
\end{equation*}
Thus $c<k-1$ and $\lambda=1+(k-1-c)/(k-3)>1$. For an integer $q=k+r$ with $1\le r<k$ and $\Phi(K_q)=-\lambda$, we have
\begin{equation*}
k-1-c=\frac{r(k-r)-\lambda}{k+r}<3k-(k+r)-\frac{2k^2}{k+r}\le(3-2\sqrt2)k<k-3.
\end{equation*}
Hence $1<\lambda<2$. 
\begin{lemma}\label{lem:induction}
Every nonempty connected graph $G$ satisfies
\begin{equation}\label{eq:induction-main}
	\Phi(G)+(2-\lambda)D_k(G)\ge
	\begin{cases}
		0, & \text{if some block of $G$ is a cycle},\\
		-\lambda, & \text{if $G=K_n$ and $n>k$},\\
		-2(\lambda-1), & \text{otherwise}.
	\end{cases}
\end{equation}
\end{lemma}
\begin{proof}[\bf Proof]
	We proceed by induction on $n$.
	
	\begin{enumerate}[label=\textbf{Case \arabic*.},
		ref=\arabic*,leftmargin=0pt,itemindent=*]
		
		\item\label{case:induction-1}
		$n\le k$. Since $f_k(G)=m$ and $D_k(G)=(k-1)n-2m$, we have
		\begin{equation*}
			\Phi(G)+(2-\lambda)D_k(G)
			=2m-cn+(2-\lambda)((k-1)n-2m)=2(\lambda-1)(m-n)\ge-2(\lambda-1).
		\end{equation*}
		If some block of $G$ is a cycle, then $m\ge n$, and hence $\Phi(G)+(2-\lambda)D_k(G)\ge0$.
		
		\item\label{case:induction-2}
		$G=K_n$ and $n>k$. Write $n=ak+r$, where $a\ge1$ and $0\le r<k$. By Lemma~\ref{lem:clique},
		\[
		\Phi(K_n)=(k-1-c)n-r(k-r)
		=\Phi(K_{k+r})+(a-1)k(k-1-c).
		\]
		Since $\Phi(K_k)=k(k-1-c)>0$ and $\Phi(K_{k+r})\ge-\lambda$ for $1\le r<k$, we have $\Phi(K_n)\ge-\lambda$. Together with $D_k(K_n)=0$, this gives \eqref{eq:induction-main}.
		
		\item\label{case:induction-3}
		$n>k$ and $G$ is noncomplete.
		
		\begin{enumerate}[label=\textbf{Subcase \arabic{enumi}.\arabic*.},
			ref=\arabic{enumi}.\arabic*,leftmargin=0pt,itemindent=*]
			
			\item\label{subcase:induction-3-1}
			$G$ has a leaf. Let $v$ be a leaf of $G$ with neighbor $x$,
			and put $H=G-v$. Since $f_k(G)=f_k(H)+1$,
			we have $\Phi(G)-\Phi(H)=2-c$. Moreover,
			\[
			D_k(G)-D_k(H)
			=k-2+(k-2-d_H(x))_+-(k-1-d_H(x))_+
			\ge k-3.
			\]
			By $c+(k-3)\lambda=2k-4$, we obtain
			\begin{equation*}
				\Phi(G)+(2-\lambda)D_k(G)
				\ge\Phi(H)+(2-\lambda)D_k(H)
				+2-c+(2-\lambda)(k-3)=\Phi(H)+(2-\lambda)D_k(H).
			\end{equation*}
			Since $H$ is connected and every block of $G$ that is a cycle
			remains a block of $H$, induction gives \eqref{eq:induction-main}
			unless $H$ is complete of order greater than $k$.
			If $H$ is complete of order greater than $k$,
			then $d_H(x)\ge k$ and $D_k(G)-D_k(H)=k-2$.
			Hence, by Case~\ref{case:induction-2},
			\[
			\Phi(G)+(2-\lambda)D_k(G)
			\ge-\lambda+2-c+(2-\lambda)(k-2)
			=-2(\lambda-1).
			\]
			
			\item\label{subcase:induction-3-2}
			$\delta(G)\ge2$ and $G$ has a complete end block of order
			at least $k+1$. Let $K_q$ be such an end block and let $x$
			be its cut vertex. Put $H=G-(V(K_q)\setminus\{x\})$.
			Since $H$ is connected and $G$ is noncomplete,
			we have $d_H(x)\ge1$.
			Taking optimal $k$-partitions of $H$ and $K_q$ with $x$
			in the first part gives $f_k(G)=f_k(H)+f_k(K_q)$.
			By Case~\ref{case:induction-2},
			$\Phi(G)-\Phi(H)=\Phi(K_q)+c\ge c-\lambda$.
			Since every vertex of $K_q$ has degree at least $k$ in $G$,
			we have
			\begin{equation*}
			D_k(H)-D_k(G)=(k-1-d_H(x))_+\le k-2.
			\end{equation*}
			Consequently,
			\begin{equation*}
				\Phi(G)+(2-\lambda)D_k(G)
				\ge\Phi(H)+(2-\lambda)D_k(H)
				+c-\lambda-(2-\lambda)(k-2)=\Phi(H)+(2-\lambda)D_k(H).
			\end{equation*}
			Since every block of $G$ that is a cycle remains a block
			of $H$, induction gives \eqref{eq:induction-main}
			unless $H$ is complete of order greater than $k$.
			If $H$ is complete of order greater than $k$,
			then $d_H(x)\ge k$ and $D_k(H)=D_k(G)=0$.
			By Case~\ref{case:induction-2} and $1<\lambda<2$, we have
			\[
			\Phi(G)+(2-\lambda)D_k(G)
			\ge-\lambda+c-\lambda
			=-\lambda+(2-\lambda)(k-2)
			\ge-2(\lambda-1).
			\]
			
			\item\label{subcase:induction-3-3}
			$\delta(G)\ge2$ and $G$ has no complete end block of order
			at least $k+1$. By Lemma~\ref{lem:common-i},
			\[
			f_k(G)\ge\frac{k-1}{k}m+a_kn
			-\frac{a_k-1/k}{k-3}D_k(G).
			\]
			Since $c=2ka_k$ and $2-\lambda=(2ka_k-2)/(k-3)$,
			we obtain $\Phi(G)+(2-\lambda)D_k(G)\ge0$.
			
		\end{enumerate}
	\end{enumerate}
	
	Combining Cases~\ref{case:induction-1}--\ref{case:induction-3},
	we complete the induction.
\end{proof}
\begin{proof}[\bf Proof of Theorem \ref{thm:detla>=k-1}]
Since $\delta(G)\ge k-1$, we have $D_k(G)=0$ and $n\ge k$. By Lemma~\ref{lem:induction} and $c=2ka_k$,
\begin{equation*}\label{eq:exact-min-degree}
	f_k(G)\ge\frac{k-1}{k}m+a_kn-
	\begin{cases}
		0, & \text{if some block of $G$ is a cycle},\\
		\lambda/(2k), & \text{if $G=K_n$ and $n>k$},\\
		(\lambda-1)/k, & \text{otherwise}.
	\end{cases}
\end{equation*}
Since $1<\lambda<2$ and $n\ge k$, we have $(\lambda-1)/k<\lambda/(2k)<n/k^2$. Together with $a_k=\sqrt2-1-1/(2k)+O(k^{-2})$, this gives
\begin{equation*}
f_k(G)\ge\frac{k-1}{k}m+a_kn-\frac{\lambda}{2k}=\frac{k-1}{k}m+
\left(\sqrt2-1-\frac1{2k}+O(k^{-2})\right)n.
\end{equation*}
By the construction in Section~\ref{subsec:1.3}, the coefficient $a_k$ is best possible for graphs of arbitrarily large order. This completes the proof of Theorem~\ref{thm:detla>=k-1}.
\end{proof}
\subsection{Proof of Theorem \ref{thm:k-1connected}}
By Lemma~\ref{lem:common-ii}, we obtain the following proof of Theorem~\ref{thm:k-1connected}.
\begin{proof}[\bf Proof of Theorem \ref{thm:k-1connected}]
	Let $G$ be a noncomplete $(k-1)$-connected graph with $n$ vertices and $m$ edges. Since $G-S$ is connected for every $S\subseteq V(G)$ with $|S|\le k-2$, by Lemma~\ref{lem:common-ii},
	\begin{equation}\label{eq:connected-bound}
		f_k(G)\ge\frac{k-1}{k}m+b_kn.
	\end{equation}
	Since $b_k=\sqrt2-1-(2-\sqrt2)/(4k)+O(k^{-2})$,
	we obtain
	\begin{equation*}
	f_k(G)\ge\frac{k-1}{k}m+\left(\sqrt2-1-\frac{2-\sqrt2}{4k}+O(k^{-2})\right)n.
	\end{equation*}
	Moreover, the construction in Section~\ref{subsec:1.4} attains equality in \eqref{eq:connected-bound} for graphs of arbitrarily large order. This completes the proof.
\end{proof}
\section{Preliminary lemmas}\label{sec:Preliminary lemmas}
In this section, we establish several lemmas for the proof of Lemma~\ref{lem:common}. We first choose an extremal partition of $G$ and study its structural properties. We then assign weights to the vertices of $G$ and redistribute these weights along the edges. Finally, we establish lower bounds on the weights received by vertices in an independent set of $G[B]$. These bounds will be used in Section~\ref{sec:Proof of Lemma3.1} to complete the proof of Lemma~\ref{lem:common}.

Throughout Sections~\ref{sec:Preliminary lemmas} and~\ref{sec:Proof of Lemma3.1}, let $G$ be a graph as in Lemma~\ref{lem:common}. In Lemma \ref{lem:common-i}, take $c=2ka_k$ and $\lambda=(2k-4-c)/(k-3)$. In Lemma \ref{lem:common-ii}, take $c=2kb_k$ and $\lambda=k-1$. Put $\Phi(G)=2kf_k(G)-2(k-1)m-cn$. In Lemma \ref{lem:common-ii}, if $n<k$, deleting all but two nonadjacent vertices contradicts the condition
on $G-S$. Thus $n\ge k$. If $d(v)\le k-2$ for some $v\in V(G)$, then $G-N(v)$ is disconnected and has a component consisting of $v$, again a contradiction. Hence $\delta(G)\ge k-1$ and $D_k(G)=0$. Since ${(2-\lambda)}/{(2k)}
={(a_k-1/k)}/{(k-3)}$ in Lemma \ref{lem:common-i}, it suffices in both cases to prove 
\begin{equation*}\label{eq:common-bound}
	\Phi(G)+(2-\lambda)D_k(G)\ge0.
\end{equation*}
By Lemma~\ref{lem:clique}, for $0\le r<k$,
\begin{equation*}
\Phi(K_{k+r})+\lambda=(k+r)(k-1-c)+\lambda-r(k-r).
\end{equation*}
Put $P(r)=r^2-(c+1)r+k(k-1-c)+\lambda$. By \eqref{eq:ak} and \eqref{eq:bk}, $\min_{\substack{1\le r<k;r\in\mathbb Z}}P(r)=0$. Since $P(2)\ge0$, we have $(k+2)(k-1-c)\ge2(k-2)-\lambda$. Substituting $\lambda=1+(k-1-c)/(k-3)$ in Lemma \ref{lem:common-i}
and $\lambda=k-1$ in Lemma \ref{lem:common-ii}, we obtain
\begin{equation*}\label{eq:parameter-lower}
	k-1-c\ge
	\begin{cases}
		\displaystyle
		\frac{2k-5}{k+2+1/(k-3)}\ge\frac37,
		& \text{in Lemma \ref{lem:common-i}},\\[6pt]
		\displaystyle
		\frac{k-3}{k+2}>0,
		& \text{in Lemma \ref{lem:common-ii}}.
	\end{cases}
\end{equation*}
Taking an integer $r$ with $1\le r<k$ and $P(r)=0$, we obtain
\begin{equation*}
k-1-c=\frac{r(k-r)-\lambda}{k+r}<3k-(k+r)-\frac{2k^2}{k+r}\le(3-2\sqrt2)k.
\end{equation*}
Hence $(2\sqrt2-2)k-1<c<k-1$, and in particular $2<c<k-1$. Since $r(r-c-1)\ge0$ for $r\le0$ or $r\ge k$, we have $P(r)>0$ for such $r$. Thus $P(r)\ge0$ for every integer $r$. In (i), for $k\ge5$,
\begin{equation*}
1<\lambda=1+\frac{k-1-c}{k-3}<1+\frac{(3-2\sqrt2)k}{k-3}<\frac32.
\end{equation*}
For $k=4$, we have $c=18/7$ and $\lambda=10/7$. Hence $1<\lambda<3/2$ in (i). 

For $X\subseteq V(G)$, let $N(X)$ be the set of vertices in $V(G)\setminus X$ having a neighbor in $X$, and let $N[X]=X\cup N(X)$. For $v\in V(G)$, write $N_X(v)=N(v)\cap X$, $d_X(v)=|N_X(v)|$ and $N_X[v]=N_X(v)\cup\{v\}$. Let $T(v)=\{x\in V(G):N[x]=N[v]\}$. The distinct sets $T(v)$ partition $V(G)$ into cliques.
\subsection{An extremal partition}
For any partition $V(G)=A_1\cup\cdots\cup A_k\cup B$, adding the vertices of $B$ to $A_1,\ldots,A_k$ one at a time, each to a part containing the fewest of its neighbors, gives
\begin{equation*}
m-f_k(G)\le\sum_{i=1}^k e(A_i)+\sum_{b\in B}\left\lfloor\frac{d(b)}k\right\rfloor.
\end{equation*}
Since equality holds for $B=\emptyset$ and an optimal $k$-partition of $G$, choose a partition $V(G)=A_1\cup\cdots\cup A_k\cup B$ with $B\subseteq\{v\in V(G):d(v)\ge k\}$ such that
\begin{equation}\label{eq:extremal-partition}
	\sum_{i=1}^k e(A_i)+\sum_{b\in B}\left\lfloor\frac{d(b)}k\right\rfloor=m-f_k(G)
\end{equation}
and $\sum_{b\in B}\lfloor d(b)/k\rfloor$ is maximum. Let $A=V(G)\setminus B$. All further choices of $B$ are subject to the
preceding conditions.
\begin{lemma}\label{lem:extension}
	The following hold.
	\begin{enumerate}[label=(\alph*),ref=\thelemma(\alph*)]
		\item\label{lem:extension-a} For every $S\subseteq B$,
		\begin{equation}\label{eq:partial-extension}
			e(A\cup S)-f_k(G[A\cup S])=\sum_{i=1}^k e(A_i)+\sum_{b\in S}\left\lfloor\frac{d(b)}k\right\rfloor.
		\end{equation}
		
		\item\label{lem:extension-b} For every $S\subseteq B$ and every optimal $k$-partition of $G[A\cup S]$, each vertex $b\in B\setminus S$ has at least $\lfloor d(b)/k\rfloor$ neighbors in each part.
		
		\item\label{lem:extension-c} In every optimal $k$-partition $A_1,\ldots,A_k$ of $G[A]$, each $x\in A_i$ satisfies
		\begin{equation}\label{eq:da<dak<dxk}
		d_{A_i}(x)\le\left\lfloor\frac{d_A(x)}k\right\rfloor\le\left\lfloor\frac{d(x)}k\right\rfloor,
		\end{equation}
		 where the last bound on $d_{A_i}(x)$ is strict if $d(x)\ge k$.
	\end{enumerate}
\end{lemma}
\begin{proof}[\bf Proof]
	For any $S\subseteq B$, by the above greedy argument and \eqref{eq:extremal-partition},
	\begin{equation*}
		m-f_k(G)\le e(A\cup S)-f_k(G[A\cup S])
	+\sum_{b\in B\setminus S}
	\left\lfloor\frac{d(b)}k\right\rfloor\le\sum_{i=1}^k e(A_i)
	+\sum_{b\in B}\left\lfloor\frac{d(b)}k\right\rfloor=m-f_k(G).
	\end{equation*}
	Equality throughout gives \eqref{eq:partial-extension}, proving Lemma \ref{lem:extension-a}. In particular, taking $S=\emptyset$, we see that
	$A_1,\ldots,A_k$ is an optimal $k$-partition of $G[A]$.
	
	Let $b\in B\setminus S$ and let $X$ be a part of an optimal $k$-partition of $G[A\cup S]$. Adding $b$ to $X$ gives $f_k(G[A\cup S\cup\{b\}])\ge f_k(G[A\cup S])+d_{A\cup S}(b)-d_X(b)$. By \eqref{eq:partial-extension}, we have
	\begin{equation*}
\left\lfloor\frac{d(b)}k\right\rfloor=d_{A\cup S}(b)-f_k(G[A\cup S\cup\{b\}])+f_k(G[A\cup S])\le d_X(b).
	\end{equation*}
	
	By the optimality of $A_1,\ldots,A_k$, $d_{A_i}(x)\le d_{A_j}(x)$ for every $x\in A_i$ and $1\le j\le k$. Hence $kd_{A_i}(x)\le d_A(x)\le d(x)$ giving \eqref{eq:da<dak<dxk}. Suppose that $d_{A_i}(x)=\lfloor d(x)/k\rfloor
	\ge1$ for some $x\in A_i$. Moving $x$ from $A_i$ to $B$ changes the
	left-hand side of \eqref{eq:extremal-partition} by $-d_{A_i}(x)+\left\lfloor{d(x)}/k\right\rfloor=0$. Thus the resulting partition still satisfies \eqref{eq:extremal-partition}, whereas
	\begin{equation*}
		\sum_{b\in B\cup\{x\}}\left\lfloor\frac{d(b)}k\right\rfloor=\sum_{b\in B}\left\lfloor\frac{d(b)}k\right\rfloor+\left\lfloor\frac{d(x)}k\right\rfloor>\sum_{b\in B}\left\lfloor\frac{d(b)}k\right\rfloor,
	\end{equation*}
	a contradiction. This proves Lemma \ref{lem:extension-c}.
\end{proof}
For $b\in B$, put $e_b=d_A(b)-k\lfloor d(b)/k\rfloor$. By Lemma~\ref{lem:extension-b}, we have
\begin{equation}\label{eq:eb}
		0\le e_b=\sum_{i=1}^k\left(d_{A_i}(b)-\left\lfloor\frac{d(b)}k\right\rfloor\right)=d(b)-k\left\lfloor\frac{d(b)}k\right\rfloor-d_B(b)\le k-1-d_B(b).
\end{equation}
A color $i$ is called \emph{tight} at $b$ if $d_{A_i}(b)=\lfloor d(b)/k\rfloor$. By \eqref{eq:eb}, at least $k-e_b$ colors are tight at $b$. For each tight color $i$ at $b$, we say that every vertex in $N_{A_i}(b)$ \emph{represents} $b$. A tight color $i$ at $b$ is called \emph{full} if $N_{A_i}(b)\subseteq T(b)$.

For $x\in A_i$, put $F(x)=d_A(x)-kd_{A_i}(x)$. Suppose that $x$ represents every vertex of an independent set
$S\subseteq B$. Then $e(A_i\cup S)-e(A_i)=\sum_{b\in S}\lfloor d(b)/k\rfloor$. By Lemma~\ref{lem:extension-a}, replacing $A_i$ by $A_i\cup S$ gives an optimal $k$-partition of $G[A\cup S]$.
By the optimality of this partition, for every $j\ne i$
\begin{equation}\label{eq:representative}
d_{A_j}(x)\ge d_{A_i}(x)+|S|
\end{equation}
 Consequently,
\begin{equation}\label{eq:representative-F}
	F(x)=\sum_{j\ne i}\bigl(d_{A_j}(x)-d_{A_i}(x)\bigr)
	\ge(k-1)|S|.
\end{equation}
Since $d_B(x)\ge |S|$, we have
\begin{equation}\label{eq:representative-degree}
d(x)=kd_{A_i}(x)+F(x)+d_B(x)\ge k(d_{A_i}(x)+|S|).
\end{equation}
For fixed $B$, the inequalities \eqref{eq:representative}--\eqref{eq:representative-degree} hold for every optimal $k$-partition of $G[A]$ whenever $x\in A_i$ represents every vertex of an independent set $S\subseteq B$. In particular, every representative $x\in A_i$ satisfies $F(x)\ge k-1$ and $\lfloor d(x)/k\rfloor\ge d_{A_i}(x)+1$. A representative $x\in A_i$ is called \emph{weak} if $F(x)=k-1$, and \emph{saturated} if $\lfloor d(x)/k\rfloor=d_{A_i}(x)+1$. Subject to the preceding conditions, we further choose $B$ so that $|B|$ is maximum.
\begin{lemma}\label{lem:saturated}
	Let $b\in B$ and let $i$ be a tight color at $b$. If $J$ is a nonempty independent set of saturated
	vertices in $N_{A_i}(b)$, then
	\begin{equation*}\label{eq:saturated}
		\sum_{x\in J}(d_{A_i}(x)+1)\le d_{A_i}(b),
	\end{equation*}
	with equality only if $|J|=1$.
\end{lemma}
\begin{proof}[\bf Proof]
Put $B'=(B\setminus\{b\})\cup J$ and $A_i'=(A_i\cup\{b\})\setminus J$. Since $J$ is independent and $J\subseteq N_{A_i}(b)$, we have
\begin{equation*}
e(A_i)-e(A_i')=\sum_{x\in J}(d_{A_i}(x)+1)-d_{A_i}(b).
\end{equation*}
Since $i$ is tight at $b$ and every vertex of $J$ is saturated, we have
\begin{equation*}
\sum_{z\in B'}\left\lfloor\frac{d(z)}k\right\rfloor-\sum_{z\in B}\left\lfloor\frac{d(z)}k\right\rfloor=\sum_{x\in J}(d_{A_i}(x)+1)-d_{A_i}(b)=e(A_i)-e(A_i').
\end{equation*}
Moreover, $d(x)\ge k$ for every $x\in J$. Thus the resulting partition still satisfies \eqref{eq:extremal-partition}. By the choice of $B$, we have $\sum_{x\in J}(d_{A_i}(x)+1)\le d_{A_i}(b)$. If equality holds, then the maximality of $|B|$ gives $|J|-1=|B'|-|B|\le 0$. Since $J\ne\emptyset$, we have $|J|=1$.
\end{proof}
Let $b\in B$ and let $i$ be a tight color at $b$. By Lemma~\ref{lem:saturated}, if a saturated vertex
$x\in N_{A_i}(b)$ satisfies $d_{A_i}(x)+1=d_{A_i}(b)$, then exchanging $b$ and $x$ preserves both $\sum_{z\in B}\lfloor d(z)/k\rfloor$ and $|B|$. Subject to the preceding conditions, we further choose
the partition so that $e(A)$ is maximum, then $\sum_{z\in B}d(z)$ is minimum, and finally $\sum_T|T\cap B|^2$ is maximum, where the last sum is taken over all distinct sets $T(v)$.
\begin{lemma}\label{lem:exchange}
	The following hold.
	\begin{enumerate}[label=(\alph*),ref=\thelemma(\alph*)]
		\item\label{lem:exchange-a}
		Let $b\in B$ and let $i$ be a tight color at $b$. If $x\in N_{A_i}(b)$ is saturated, then $d_{A_i}(x)+1\le d_{A_i}(b)$. If equality holds, then $F(x)\ge k-1+e_b$. Moreover, if equality holds and $x$ is weak, then $d_B(x)\ge d_B(b)+1$.
		
		\item\label{lem:exchange-b}
		Let $b\in B$ and let $i$ be a tight color at $b$. If every vertex of $N_{A_i}(b)$ is saturated, then $N_{A_i}(b)$ induces a complete component of $G[A_i]$.
		
		\item\label{lem:exchange-c}
		Suppose that $by\in E(G[B])$, $e_b=e_y=0$ and $d_A(b)=d_A(y)$. If $T(b)\cap A\ne\emptyset$, then $d_B(y)\le d_B(b)$. If, in addition, $T(y)\cap A\ne\emptyset$, then $T(b)=T(y)$.
	\end{enumerate}
\end{lemma}
\begin{proof}[\bf Proof]
For Lemma \ref{lem:exchange-a}, taking $J=\{x\}$ in Lemma~\ref{lem:saturated} gives $d_{A_i}(x)+1\le d_{A_i}(b)$. Suppose that equality holds. Put $A'=(A\setminus\{x\})\cup\{b\}$ and $B'=(B\setminus\{b\})\cup\{x\}$. Since exchanging $b$ and $x$ preserves both $\sum_{z\in B}\lfloor d(z)/k\rfloor$ and $|B|$, the maximality of $e(A)$ gives $e(A')-e(A)=d_A(b)-1-d_A(x)\le 0$. Since $i$ is tight at $b$, we have $d_A(b)=kd_{A_i}(b)+e_b$. Consequently,
\begin{equation*}
F(x)=d_A(x)-kd_{A_i}(x)\ge d_A(b)-1-kd_{A_i}(x)=k(d_{A_i}(b)-d_{A_i}(x))-1+e_b=k-1+e_b.
\end{equation*}
If $x$ is also weak, then $F(x)=k-1$, and hence $e_b=0$ and $d_A(x)=d_A(b)-1$. Thus $e(A')=e(A)$. By the minimality of $\sum_{z\in B}d(z)$, we obtain
\begin{equation*}
0\le \sum_{z\in B'}d(z)-\sum_{z\in B}d(z)=d(x)-d(b)=d_B(x)-d_B(b)-1.
\end{equation*}

For Lemma \ref{lem:exchange-b}, let $J$ be an arbitrary maximal independent set of $G[N_{A_i}(b)]$. By the maximality of $J$ and Lemma~\ref{lem:saturated}, we have $d_{A_i}(b)\le \sum_{x\in J}(d_{A_i}(x)+1)\le d_{A_i}(b)$. Equality throughout gives $|J|=1$. Since $J$ is arbitrary, $G[N_{A_i}(b)]$ is complete. Moreover, by Lemma \ref{lem:exchange-a}, for every $x\in N_{A_i}(b)$, $d_{A_i}(b)-1\le d_{A_i}(x)\le d_{A_i}(b)-1$. Thus there is no edge between $N_{A_i}(b)$ and $A_i\setminus N_{A_i}(b)$, and hence $N_{A_i}(b)$ induces a complete component of $G[A_i]$.

For Lemma \ref{lem:exchange-c}, since $e_b=e_y=0$ and $d_A(b)=d_A(y)$, every color is tight at both $b$ and $y$, and $d_{A_j}(b)=d_{A_j}(y)$ for every $1\le j\le k$. Choose $x\in T(b)\cap A_j$ for some $j$. Since $N[x]=N[b]$ and $by\in E(G)$, we have $xy\in E(G)$ and
\begin{equation*}
d_{A_j}(x)+1=d_{A_j}(b)=d_{A_j}(y)=\left\lfloor\frac{d(x)}k\right\rfloor.
\end{equation*}
Moreover, $d_A(x)=d_A(b)-1$, and hence $F(x)=kd_{A_j}(b)-1-kd_{A_j}(x)=k-1$. Thus $x$ is a weak saturated representative of $y$. By $(a)$, $d_B(y)+1\le d_B(x)=d_B(b)+1$, giving $d_B(y)\le d_B(b)$. Suppose further that $T(y)\cap A\ne\emptyset$. By symmetry, $d_B(b)=d_B(y)$, and hence $d(b)=d(y)$. Suppose that $T(b)\ne T(y)$. By symmetry, we may assume $|T(b)\cap B|\le |T(y)\cap B|$. Choose $x'\in T(y)\cap A$. Since $N[x']=N[y]$, exchanging $b$ and $x'$ preserves the first two choices. Moreover, $d_A(x')=d_A(y)-1=d_A(b)-1$ and $d(x')=d(y)=d(b)$. Thus the exchange also preserves $e(A)$ and $\sum_{z\in B}d(z)$. By the maximality of $\sum_T|T\cap B|^2$, we have
\begin{align*}
	0&\ge (|T(b)\cap B|-1)^2-|T(b)\cap B|^2+(|T(y)\cap B|+1)^2-|T(y)\cap B|^2\\&=2(|T(y)\cap B|-|T(b)\cap B|+1)\ge 2,
\end{align*}
a contradiction. Hence $T(b)=T(y)$.
\end{proof}
\subsection{Counting edges by vertex weights}
Since $V(G)=A\cup B$, we have $2m=2e(A)+\sum_{b\in B}(2d_A(b)+d_B(b))$. By the definition of $F(x)$, we obtain
\begin{equation*}
\sum_{x\in A}F(x)=2e(A)-2k\sum_{i=1}^ke(A_i).
\end{equation*}
Thus, by \eqref{eq:extremal-partition} and the definition of $e_b$, we have
\begin{align*}
	\Phi(G)
	&=2m-2k\left(\sum_{i=1}^ke(A_i)
	+\sum_{b\in B}\left\lfloor\frac{d(b)}k\right\rfloor
	\right)-cn\\
	&=\sum_{x\in A}(F(x)-c)
	+\sum_{b\in B}\left(2d_A(b)
	-2k\left\lfloor\frac{d(b)}k\right\rfloor+d_B(b)-c\right)\\
	&=\sum_{x\in A}(F(x)-c)
	+\sum_{b\in B}(2e_b+d_B(b)-c).
\end{align*}
Assign each vertex $x\in A$ an initial weight $F(x)-c+(2-\lambda)(k-1-d(x))_+$ and each vertex $b\in B$ an initial weight $e_b$. Since $d(b)\ge k$ for every $b\in B$, we have $D_k(G)=\sum_{x\in A}(k-1-d(x))_+$.
Thus the sum of the initial weights is
\begin{equation}\label{eq:initial-weight}
	\Phi(G)+(2-\lambda)D_k(G)
	-\sum_{b\in B}(e_b+d_B(b)-c).
\end{equation}
Fix an independent set $I$ of $G[B]$. We redistribute the weights along the edges of $G$ according to the following rules.
\begin{enumerate}[label=(\Alph*),ref=(\Alph*)]
	\item\label{rule:A}
	For each $x\in A_i$ with $F(x)<k-1$, $x$ receives $1/(d_{A_i}(x)+1)$ from each vertex in $N_B(x)$. For each $j\ne i$ with $d_{A_j}(x)=d_{A_i}(x)$, $x$ receives $c/((k-1)(d_{A_i}(x)+1))$ from each vertex in $N_{A_j}(x)$.
	
	\item\label{rule:B}
	For each $b\in I$ and each tight color $i$ at $b$, choose a clique, possibly empty, in $G[N_{A_i}(b)]$
	whose vertices satisfy $F(x)<2(k-1)$. Each vertex $x$ of the clique receives $1/(d_{A_i}(x)+1)$ from each vertex in $N_B(x)\setminus N_B[b]$. For each $j\ne i$ with $d_{A_j}(x)=d_{A_i}(x)+1$, $x$ receives $1/((k-1)(d_{A_i}(x)+1))$ from each vertex in $N_{A_j}(x)\setminus N_A(b)$.
	
	\item\label{rule:C}
	Fix $b\in I$ and a tight color $i$ at $b$. Let $z$ be a vertex sending weight under \ref{rule:B} for this pair. If a vertex $x$ receiving such weight from $z$ is weak and satisfies $N_{A_i}(x)\subseteq N_{A_i}(b)$, then we may replace all such transfers from $z$ by a transfer of one unit from $z$ to $x$. If $z\in A$, we also require $N_B(x)\subseteq N_B[b]$.
\end{enumerate}
For each fixed $b$ and $i$, a vertex $z$ sends at most one unit under \ref{rule:C}, while a vertex $x$ may receive one unit from each of several neighbors. Since $I$ is independent and $F(x)<2(k-1)$ for every
vertex $x$ chosen in \ref{rule:B}, by \eqref{eq:representative-F}, each such vertex represents exactly one vertex of $I$.
\begin{lemma}\label{lem:weight}
	After the weight transfers, every vertex has nonnegative weight. Moreover, every vertex $z\in A$ with $F(z)\ge k-1$ has weight at least $k-1-c$.
\end{lemma}
\begin{proof}[\bf Proof]
Fix $z\in V(G)$ and a part $A_i$ not containing $z$. Let $a_i$ be the number of vertices in $A_i$ receiving
one unit of weight from $z$ under \ref{rule:C}, and let $H$ be the subgraph induced by the other vertices in $A_i$ receiving weight from $z$. Let $p_i=\alpha(H)$. Since $d_H(x)\le d_{A_i}(x)$ for every $x\in V(H)$, we have
\begin{equation}\label{eq:independent-weight}
	p_i=\alpha(H)
	\ge \sum_{x\in V(H)}\frac{1}{d_H(x)+1}
	\ge \sum_{x\in V(H)}\frac{1}{d_{A_i}(x)+1}.
\end{equation}
Choose a maximum independent set of $H$.
\begin{claim}\label{claim:independent}
	The $a_i+p_i$ selected vertices form an independent set.
\end{claim}
\begin{proof}
Let $x\in A_i$ receive one unit of weight from $z$ under \ref{rule:C}, and let $b\in I$ be the vertex represented by $x$. Since $N_{A_i}(x)\subseteq N_{A_i}(b)$, every vertex in $N_{A_i}(x)$ represents $b$. By \eqref{eq:representative-F}, none of these vertices can receive weight under \ref{rule:A}. Since every vertex chosen in \ref{rule:B} represents exactly one vertex of $I$, none can receive weight under \ref{rule:B} or \ref{rule:C} for another vertex of $I$. By \ref{rule:C}, all transfers from $z$ under \ref{rule:B} for $b$ and $i$ are replaced by one unit from $z$ to $x$. Hence $x$ is nonadjacent to every other vertex in $A_i$ receiving weight from $z$. Since the $p_i$ selected vertices form an independent set, so do the $a_i+p_i$ selected vertices.
\end{proof}
For each selected representative, add the vertex $b\in I$ it represents to $A_i$. By \ref{rule:B} and \ref{rule:C}, we have $z\notin N[b]$ for each such vertex $b$. Moreover, $b$ has exactly one neighbor among the selected vertices. Otherwise, two selected neighbors of $b$ would both represent $b$ and hence belong to the same clique chosen in \ref{rule:B}, contrary to Claim~\ref{claim:independent}. Since $I$ is independent and $i$ is tight at each added vertex, by Lemma~\ref{lem:extension}$(a)$, the resulting partition is optimal. For each selected vertex $x$ receiving weight under \ref{rule:A}, its degree in $A_i$ remains unchanged and $d_{A_j}(x)=d_{A_i}(x)$ for some $j\ne i$. For each selected vertex $x$ receiving weight under \ref{rule:B} or \ref{rule:C}, its degree in $A_i$ increases by one. By \eqref{eq:representative} and $F(x)<2(k-1)$, there exists some $j\ne i$ such that $d_{A_j}(x)=d_{A_i}(x)+1$. Thus each selected vertex can be moved to another part without changing the number of internal edges. By Claim~\ref{claim:independent}, all these moves can be made simultaneously.

Since $0<c<k-1$, by \ref{rule:A}--\ref{rule:C} and \eqref{eq:independent-weight}, the total weight sent from $z$ to $A_i$ is at most
\begin{equation*}
a_i+\sum_{x\in V(H)}\frac{1}{d_{A_i}(x)+1}\le a_i+p_i.
\end{equation*}
Suppose first that $z\in B$. Since none of the vertices added to $A_i$ belongs to $N[z]$, by Lemma~\ref{lem:extension}$(b)$, we have $d_{A_i}(z)-a_i-p_i\ge \left\lfloor{d(z)}/k\right\rfloor$ for $1\le i\le k$. Consequently,
\begin{equation*}
\sum_{i=1}^k(a_i+p_i)\le \sum_{i=1}^k\left(d_{A_i}(z)-\left\lfloor\frac{d(z)}k\right\rfloor\right)=e_z.
\end{equation*}
Thus $z$ sends at most $e_z$ units of weight and hence has nonnegative final weight. Suppose next that $z\in A_j$. By \ref{rule:A}--\ref{rule:C}, all the $a_i+p_i$ selected vertices can be moved to $A_j$ without changing the number of internal edges. Since $z$ is adjacent to all the selected vertices and nonadjacent to the vertices added to $A_i$, the optimality of the resulting partition gives $d_{A_j}(z)+a_i+p_i\le d_{A_i}(z)-a_i-p_i$ and $d_{A_j}(z)+a_i+p_i\le d_{A_h}(z)$ for $h\ne i,j$. Equivalently, for $h\ne i,j$ 
\begin{equation}\label{eq:degree-difference}
		d_{A_i}(z)-d_{A_j}(z)\ge 2(a_i+p_i),\qquad d_{A_h}(z)-d_{A_j}(z)\ge a_i+p_i,
\end{equation}
If $z$ sends positive weight, then $a_i+p_i\ge 1$ for some $i\ne j$. By \eqref{eq:degree-difference}, for every $i\ne j$, we have $d_{A_i}(z)-d_{A_j}(z)\ge \max\{1,2(a_i+p_i)\}\ge 1+a_i+p_i$. Consequently,
\begin{equation}\label{eq:weight-F}
	F(z)=\sum_{i\ne j}
	\bigl(d_{A_i}(z)-d_{A_j}(z)\bigr)
	\ge k-1+\sum_{i\ne j}(a_i+p_i),
\end{equation}
with strict inequality if $a_i+p_i\ge 2$ for some $i\ne j$. Since $z$ sends at most $\sum_{i\ne j}(a_i+p_i)$
units of weight, its final weight is at least
\begin{equation*}
F(z)-c-\sum_{i\ne j}(a_i+p_i)\ge k-1-c>0.
\end{equation*}
If $z$ sends no weight and $F(z)\ge k-1$, then its final weight is at least $F(z)-c\ge k-1-c$. It remains to consider a vertex $x\in A_i$ with $F(x)<k-1$. By \eqref{eq:weight-F}, $x$ sends no weight. If $d_{A_i}(x)=0$, then $F(x)=d_A(x)$. By {\rm(A)}, $x$ receives $d_B(x)$ units of weight. If $d(x)<k-1$, then we are in the case of Lemma~\ref{lem:common-i}, where $c+(k-3)\lambda=2k-4$, $\lambda>1$ and $\delta(G)\ge2$. Thus the final weight of $x$ is at least
\begin{align*}
	F(x)-c+(2-\lambda)(k-1-d(x))_++d_B(x)&=d(x)-c+(2-\lambda)(k-1-d(x))_+\\&=
\begin{cases}
	d(x)-c>0, & \text{if } d(x)\ge k-1,\\
	(\lambda-1)(d(x)-2)\ge 0,
	& \text{if } d(x)<k-1.
\end{cases}
\end{align*}
Suppose that $d_{A_i}(x)>0$. By Lemma~\ref{lem:extension-c}, $d(x)\ge d_A(x)\ge kd_{A_i}(x)\ge k$, and hence $d(x)\ge k(d_{A_i}(x)+1)$. Consequently, $d_B(x)=d(x)-kd_{A_i}(x)-F(x)\ge k-F(x)$. Since $F(x)=\sum_{j\ne i}(d_{A_j}(x)-d_{A_i}(x))$ and each term in the sum is a nonnegative integer, there are at least $k-1-F(x)$ indices $j\ne i$ such that $d_{A_j}(x)=d_{A_i}(x)$. By \ref{rule:A}, the final weight of $x$ is at least
\begin{equation*}
	F(x)-c+\frac{k-F(x)}{d_{A_i}(x)+1}
+\frac{cd_{A_i}(x)(k-1-F(x))}
{(k-1)(d_{A_i}(x)+1)}=
\frac{k-c}{d_{A_i}(x)+1}
+\frac{(k-1-c)d_{A_i}(x)F(x)}
{(k-1)(d_{A_i}(x)+1)}>0.
\end{equation*}
This completes the proof.
\end{proof}
For each representative of a vertex in $I$, divide its final weight among the vertices of $I$ it represents.
If each $b\in I$ receives weight at least $w_b$, then by Lemma~\ref{lem:weight} and \eqref{eq:initial-weight},
\begin{equation}\label{eq:total-weight}
	\Phi(G)+(2-\lambda)D_k(G)
	\ge \sum_{b\in B}(e_b+d_B(b)-c)
	+\sum_{b\in I}w_b.
\end{equation}
\subsection{Weights of representatives}
A vertex in $A$ may represent more than one vertex of $I$. The following lemma gives a lower bound on the weight that each representative can give to the vertices it represents.
\begin{lemma}\label{lem:representative-weight}
	Let $z\in A_j$ and let $U$ be the nonempty set of vertices of $I$ represented by $z$. The final weight of $z$ can be divided among the vertices of $U$ so that each $b\in U$ receives at least $k-1-c$, with the following additional amounts:
	\begin{enumerate}[label=(\alph*),ref=\thelemma(\alph*)]
		\item\label{lem:representative-weight-a}
		If $|U|\ge2$, then $b$ receives additional weight at least $\frac{c}{2}(1-\frac{e_b}{k-1})$.
		
		\item\label{lem:representative-weight-b}
		If $e_b=0$ and $F(z)>k-1$, then $b$ receives additional weight at least $1$. If, in addition, $F(z)\ge(k-1)|U|+2$, then the additional weight is at least
		\begin{equation}\label{eq:additional-weight}
			\min\left\{
			1+\frac{c}{2},
			\sum_{i\ne j}
			\left\lceil
			\frac{d_{A_i}(z)-d_{A_j}(z)-|U|}{2}
			\right\rceil
			\right\}.
		\end{equation}
	\end{enumerate}
	If both Lemma \ref{lem:representative-weight-a} and Lemma \ref{lem:representative-weight-b} apply, we take the larger of the two lower bounds.
\end{lemma}
\begin{proof}[\bf Proof]
Let $J$ be the total weight sent by $z$. For $i\ne j$, let $v_i$ be the number of vertices in $U$ at which color $i$ is not tight. By \eqref{eq:eb}, we have $\sum_{i\ne j}v_i\le \sum_{b\in U}e_b$. Let $a_i$ and $p_i$ be defined as in the proof of Lemma~\ref{lem:weight}.
 \begin{claim}\label{claim:surplus-degree}
	For every $i\ne j$,
	\begin{equation}\label{eq:surplus-degree}
			d_{A_i}(z)-d_{A_j}(z)\ge |U|+2a_i,\qquad d_{A_i}(z)-d_{A_j}(z)\ge |U|+2(a_i+p_i)-v_i.
	\end{equation}
\end{claim}
\begin{proof}
Consider the $a_i$ vertices in $A_i$ receiving one unit of weight from $z$ under \ref{rule:C}. For each such vertex $x$, let $b\in I$ be the vertex represented by $x$. By \ref{rule:B} and \ref{rule:C}, $zb\notin E(G)$ and hence $b\notin U$. By \ref{rule:C} and the independence of $I$, $N_B(x)\cap U\subseteq N_B[b]\cap U=\emptyset$. Add the vertices of $I$ represented by these $a_i$ vertices to $A_i$ and all vertices of $U$ to $A_j$. By the definition of representatives, the independence of $I$ and Lemma~\ref{lem:extension-a}, the resulting
partition is optimal. For each of the $a_i$ vertices $x$, since $d_{A_j}(x)=d_{A_i}(x)+1$ and $N_B(x)\cap U=\emptyset$, its degrees in the two parts are equal after the additions. Since these $a_i$ vertices form an independent set, moving them simultaneously to $A_j$ preserves optimality. It follows that $d_{A_j}(z)+|U|+a_i\le d_{A_i}(z)-a_i$.

Next, consider all the $a_i+p_i$ vertices selected in the proof of Lemma~\ref{lem:weight}. Add the vertices of $I$ they represent to $A_i$ and the $|U|-v_i$ vertices of $U$ at which color $i$ is tight to $A_j$. By Lemma~\ref{lem:extension-a}, the resulting partition is again optimal. If a selected vertex is adjacent to a vertex added to $A_j$, then it represents that vertex, contrary to the fact that each selected vertex represents either no vertex of $I$ or exactly one vertex of $I\setminus U$. Thus none of the selected vertices has a neighbor among the vertices added to $A_j$. By \ref{rule:A}--\ref{rule:C}, after the additions, each selected vertex has equal degrees in the two parts. Since the selected vertices form an independent set, moving them simultaneously to $A_j$ preserves optimality. It follows that $d_{A_j}(z)+|U|-v_i+a_i+p_i \le d_{A_i}(z)-a_i-p_i$.
\end{proof}
Since $z\in A_j$ and $2<c<k-1$, by \ref{rule:A}--\ref{rule:C} and \eqref{eq:independent-weight}, the weight sent from $z$ to $A_i$ is at most $a_i+cp_i/(k-1)$. By \eqref{eq:surplus-degree},
\begin{equation*}
a_i+\frac{c}{k-1}p_i=\frac{k-1-c}{k-1}a_i+\frac{c}{k-1}(a_i+p_i)\le\frac{d_{A_i}(z)-d_{A_j}(z)-|U|}{2}+\frac{cv_i}{2(k-1)}.
\end{equation*}
Consequently,
\begin{align}\label{eq:sent-weight}
J\le\sum_{i\ne j}\left(a_i+\frac{c}{k-1}p_i\right)&\le\frac{F(z)-(k-1)|U|}{2}+\frac{c}{2(k-1)}\sum_{i\ne j}v_i\notag\\&\le\frac{F(z)-(k-1)|U|}{2}+\frac{c}{2(k-1)}\sum_{b\in U}e_b.
\end{align}
If $e_b=0$ for every $b\in U$, then $v_i=0$ for every $i\ne j$. By \eqref{eq:surplus-degree},
\begin{equation*}
J\le\sum_{i\ne j}(a_i+p_i)\le\sum_{i\ne j}\left\lfloor\frac{d_{A_i}(z)-d_{A_j}(z)-|U|}{2}\right\rfloor.
\end{equation*}
Consequently,
\begin{equation}\label{eq:surplus-weight}
	F(z)-(k-1)|U|-J\ge\sum_{i\ne j}\left\lceil\frac{d_{A_i}(z)-d_{A_j}(z)-|U|}{2}\right\rceil.
\end{equation}
Suppose first that $U=\{b\}$. By Lemma~\ref{lem:weight}, $b$ receives weight at least $k-1-c$. If $e_b=0$ and $F(z)>k-1$, then by \eqref{eq:surplus-weight}, the weight received by $b$ is at least
\begin{equation*}
F(z)-c-J\ge k-1-c+\sum_{i\ne j}\left\lceil\frac{d_{A_i}(z)-d_{A_j}(z)-1}{2}\right\rceil.
\end{equation*}
Since $d_{A_i}(z)-d_{A_j}(z)\ge 1$ for every $i\ne j$ and $F(z)>k-1$, the sum on the right-hand side is at least $1$. This proves Lemma \ref{lem:representative-weight-b}.

Suppose next that $|U|\ge 2$. By \eqref{eq:representative-F}, $F(z)\ge(k-1)|U|$. Assign to each $b\in U$ weight $k-1-c+(1-{e_b}/{(k-1)})c/2$. By \eqref{eq:sent-weight}, the remaining weight is at least
\begin{align}
	&F(z)-c-J-\sum_{b\in U}
	\left(k-1-c+\frac{c}{2}
	\left(1-\frac{e_b}{k-1}\right)\right)
	\notag\\
	&\quad=\frac{(|U|-2)c}{2}
	+F(z)-(k-1)|U|-J
	+\frac{c}{2(k-1)}\sum_{b\in U}e_b
	\notag\\
	&\quad\ge\frac{(|U|-2)c}{2}
	+\frac{F(z)-(k-1)|U|}{2}
	\ge 0. \label{eq:remaining-weight}
\end{align}
This proves Lemma \ref{lem:representative-weight-a}. Since $c/2>1$, by \eqref{eq:additional-weight}, each vertex $b\in U$ with $e_b=0$ needs at most one further unit of weight to satisfy Lemma \ref{lem:representative-weight-b}. We may assume that further weight is required, and hence $F(z)\ge (k-1)|U|+2$. If $e_b>0$ for some $b\in U$, then at most $|U|-1$ vertices need further weight.
By \eqref{eq:remaining-weight}, the remaining weight is at least
\begin{equation*}
\frac{(|U|-2)c}{2}+\frac{F(z)-(k-1)|U|}{2}\ge\frac{(|U|-2)c}{2}+1\ge |U|-1.
\end{equation*}
Suppose that $e_b=0$ for every $b\in U$. Since further weight is required, by \eqref{eq:additional-weight},
\begin{equation*}
\sum_{i\ne j}\left\lceil\frac{d_{A_i}(z)-d_{A_j}(z)-|U|}{2}\right\rceil>\frac{c}{2}>1.
\end{equation*}
Thus, by \eqref{eq:surplus-weight}, $F(z)-(k-1)|U|-J\ge 2$. By \eqref{eq:remaining-weight}, the remaining
weight is at least
\begin{equation*}
\frac{(|U|-2)c}{2}+F(z)-(k-1)|U|-J\ge\frac{(|U|-2)c}{2}+2\ge |U|.
\end{equation*}
In either case, the remaining weight suffices to satisfy Lemma \ref{lem:representative-weight-b} for every $b\in U$.
\end{proof}
For a fixed vertex $b\in B$, by \eqref{eq:eb}, $d_A(b)=k\lfloor d(b)/k\rfloor+e_b$ and $0\le e_b\le k-1-d_B(b)$. Put
\begin{equation*}\label{eq:beta}
	\beta=\min\left\{
	\frac{k-d_B(b)-e_b}{\lfloor d(b)/k\rfloor},
	1-\frac{e_b}{k-1}
	\right\}.
\end{equation*}
Clearly, $0\le\beta\le 1$.
\begin{lemma}\label{lem:tight-color}
	For every $b\in I$, each tight color at $b$ contributes at least $(k-1-c)\lfloor d(b)/k\rfloor$ to $w_b$
	in \eqref{eq:total-weight}. If $e_b>0$ or the color is not full, then its contribution is at least $(k-1-c)\lfloor d(b)/k\rfloor+\beta$. If $e_b=0$, then $\beta$ may be replaced by the sum of the additional weights given by Lemma~\ref{lem:representative-weight}$(b)$ whenever this sum is larger.
\end{lemma}
\begin{proof}[\bf Proof]
Fix a tight color $i$ at $b$. By Lemma~\ref{lem:representative-weight}, the vertices in $N_{A_i}(b)$ contribute at least $(k-1-c)d_{A_i}(b)$ to $w_b$.
 \begin{claim}\label{claim:additional-contribution}
	Let $x\in N_{A_i}(b)$ satisfy $k-1\le F(x)\le k-1+e_b<2(k-1)$ and $d(x)\ge k(d_{A_i}(x)+2)$. If $d_{A_j}(x)=d_{A_i}(x)+1$ for every other tight color $j$ at $b$, then choosing $\{x\}$ in \ref{rule:B} gives $x$ additional weight at least $\beta$.
\end{claim}
\begin{proof}
Since $d_B(x)=d(x)-kd_{A_i}(x)-F(x)\ge k+1-e_b$, we have $|N_B(x)\setminus N_B[b]|\ge k-d_B(b)-e_b$. There are at least $k-1-e_b$ other tight colors at $b$. For each such color $j$, $|N_{A_j}(x)\setminus N_A(b)|
\ge d_{A_j}(x)-d_{A_j}(b)=d_{A_i}(x)+1-d_{A_i}(b)$. Thus, by \ref{rule:B}, $x$ receives weight at least
\begin{equation}\label{eq:extra-contribution}
	\frac{k-d_B(b)-e_b}{d_{A_i}(x)+1}
	+\frac{(k-1-e_b)
		(d_{A_i}(x)+1-d_{A_i}(b))_+}
	{(k-1)(d_{A_i}(x)+1)}.
\end{equation}
If $d_{A_i}(x)+1\le d_{A_i}(b)$, then the first term is at least $\beta$. Otherwise, \eqref{eq:extra-contribution} equals
\begin{equation*}
\frac{d_{A_i}(b)}{d_{A_i}(x)+1}\cdot\frac{k-d_B(b)-e_b}{d_{A_i}(b)}+\left(1-\frac{d_{A_i}(b)}{d_{A_i}(x)+1}\right)\left(1-\frac{e_b}{k-1}\right)\ge\beta.
\end{equation*}
Since $F(x)<2(k-1)$, by \eqref{eq:representative-F}, $x$ represents only $b$ in $I$, and hence all this weight can be assigned to $b$.
\end{proof}
\begin{enumerate}[label=\textbf{Case \arabic*.},
	ref=\arabic*,leftmargin=0pt,itemindent=*]
	
	\item\label{case:color-weight-positive}
	$e_b>0$.
	
	If $e_b=k-1$, then $\beta=0$. Thus we may assume that
	$0<e_b<k-1$. Suppose that there is a weak vertex
	$x\in N_{A_i}(b)$ that is not saturated. Then $F(x)=k-1$
	and $d(x)\ge k(d_{A_i}(x)+2)$. By \eqref{eq:representative},
	$d_{A_j}(x)=d_{A_i}(x)+1$ for every $j\ne i$.
	Choosing $\{x\}$ in \ref{rule:B} and applying
	Claim~\ref{claim:additional-contribution} gives the desired bound.
	Thus every weak vertex in $N_{A_i}(b)$ is saturated.
	If all vertices in $N_{A_i}(b)$ are weak, then by
	Lemma~\ref{lem:exchange-b},
	$d_{A_i}(x)+1=d_{A_i}(b)$ for every $x\in N_{A_i}(b)$.
	By Lemma~\ref{lem:exchange-a},
	$F(x)\ge k-1+e_b>k-1$, a contradiction.
	Hence there exists $x\in N_{A_i}(b)$ with $F(x)>k-1$.
	Choose $\{x\}$ in \ref{rule:B} if $F(x)\le k-1+e_b$
	and $d(x)\ge k(d_{A_i}(x)+2)$, and choose the empty set
	otherwise. If $x$ represents at least two vertices of $I$,
	then by Lemma~\ref{lem:representative-weight-a}, its additional
	contribution to $b$ is at least
	$\left(1-{e_b}/{(k-1)}\right)c/2
	\ge 1-{e_b}/{(k-1)}\ge\beta$.
	Thus we may assume that $x$ represents only $b$ in $I$.
	Let $J$ be the total weight sent by $x$.
	Before counting the weight received by $x$, its additional
	contribution to $b$ is at least $F(x)-(k-1)-J$.
	
	Suppose that $x$ sends one unit of weight under \ref{rule:C}
	to a vertex $y\in A_j$ representing $b'\in I$.
	By \ref{rule:B} and \ref{rule:C}, $xb'\notin E(G)$,
	and hence $b'\ne b$. Since $N_B(y)\subseteq N_B[b']$
	and $I$ is independent, $yb\notin E(G)$.
	Add $b$ to $A_i$ and $b'$ to $A_j$.
	By Lemma~\ref{lem:extension-a}, the resulting partition
	is optimal. Since $d_{A_i}(y)=d_{A_j}(y)+1$
	and $yb\notin E(G)$, moving $y$ to $A_i$ preserves optimality.
	Comparing the degrees of $x$ in the parts gives
	$d_{A_i}(x)+2\le d_{A_j}(x)-1$ and
	$d_{A_i}(x)+2\le d_{A_h}(x)$ for $h\ne i,j$.
	Consequently, $F(x)\ge 3+2(k-2)=2k-1$.
	By \eqref{eq:sent-weight},
	\begin{equation*}
		F(x)-(k-1)-J
		\ge\frac12\left(F(x)-(k-1)-\frac{ce_b}{k-1}\right)
		\ge\frac12\left(k-\frac{ce_b}{k-1}\right)
		\ge 1-\frac{e_b}{k-1}\ge\beta.
	\end{equation*}
	Thus we may assume that $x$ sends no weight under \ref{rule:C}.
	By the proof of Lemma~\ref{lem:weight},
	\begin{equation*}
		J\le\sum_{j\ne i}p_j\le F(x)-(k-1).
	\end{equation*}
	If the second inequality is strict, then
	$F(x)-(k-1)-J\ge 1\ge\beta$.
	Thus we may assume that equality holds in the second inequality.
	By \eqref{eq:degree-difference} and \eqref{eq:weight-F},
	for every $j\ne i$, $p_j\le 1$ and
	$d_{A_j}(x)=d_{A_i}(x)+1+p_j$.
	In particular, $F(x)-(k-1)=\sum_{j\ne i}p_j\le k-1$.
	Suppose that for some $j$ with $p_j=1$, every vertex in $A_j$
	receiving weight from $x$ has $F\ge k-1$.
	Then $x$ sends weight to $A_j$ only under \ref{rule:B}.
	By \eqref{eq:independent-weight}, the weight sent from $x$
	to $A_j$ is at most $1/(k-1)$.
	Thus $J\le\sum_{h\ne i}p_h-1+{1}/{(k-1)}$ and
	\begin{equation*}
		F(x)-(k-1)-J\ge 1-\frac{1}{k-1}
		\ge 1-\frac{e_b}{k-1}\ge\beta.
	\end{equation*}
	
	We may therefore assume that for every $j$ with $p_j=1$,
	there is a vertex $y\in A_j$ receiving weight from $x$
	with $F(y)<k-1$.
	Since $y$ receives weight under \ref{rule:A},
	$d_{A_i}(y)=d_{A_j}(y)$.
	Moving $y$ to $A_i$ gives an optimal partition of $G[A]$
	in which the internal degree of $x$ is $d_{A_i}(x)+1$.
	By Lemma~\ref{lem:extension-c},
	$d(x)\ge k(d_{A_i}(x)+2)$.
	If $yb\notin E(G)$, then adding $b$ to $A_i$
	and moving $y$ to $A_i$ preserves optimality.
	As above, this gives $F(x)\ge 2k-1$,
	contrary to $F(x)\le 2k-2$.
	Thus $yb\in E(G)$. Since $F(y)<k-1$, $y$ does not
	represent $b$, and hence color $j$ is not tight at $b$.
	Consequently, $F(x)-(k-1)=\sum_{j\ne i}p_j\le e_b$
	and $d_{A_j}(x)=d_{A_i}(x)+1$ for every other tight
	color $j$ at $b$.
	Thus $\{x\}$ has been chosen in \ref{rule:B},
	and Claim~\ref{claim:additional-contribution}
	gives the desired bound.
	
	\item\label{case:color-weight-nonfull}
	$e_b=0$ and $N_{A_i}(b)\nsubseteq T(b)$.
	
	If there exists $x\in N_{A_i}(b)$ with $F(x)>k-1$,
	then by Lemma~\ref{lem:representative-weight-b},
	its additional contribution to $b$ is at least $1\ge\beta$.
	If there is a weak vertex $x\in N_{A_i}(b)$
	that is not saturated, then choosing $\{x\}$ in \ref{rule:B}
	and applying Claim~\ref{claim:additional-contribution}
	gives the desired bound.
	Thus we may assume that every vertex in $N_{A_i}(b)$
	is weak and saturated.
	By Lemma~\ref{lem:exchange-a} and \ref{lem:exchange-b},
	$N_{A_i}(b)$ is a complete component of $G[A_i]$,
	and for every $x\in N_{A_i}(b)$,
	$d_A(x)=d_A(b)-1$ and $d_B(x)\ge d_B(b)+1$.
	If $N_B(x)\setminus N_B[b]\ne\emptyset$ for some
	$x\in N_{A_i}(b)$, then choosing $\{x\}$ in \ref{rule:B}
	and applying \ref{rule:C} gives $x$ one unit of weight
	from a vertex in $N_B(x)\setminus N_B[b]$.
	Otherwise, for every $x\in N_{A_i}(b)$,
	$N_B(x)\subseteq N_B[b]$ and $d_B(x)\ge |N_B[b]|$,
	hence $N_B(x)=N_B[b]$.
	Since $N_{A_i}(b)\nsubseteq T(b)$, there exists
	$x\in N_{A_i}(b)\setminus T(b)$.
	As $N_B(x)=N_B[b]$ and $N[x]\ne N[b]$,
	we have $N_A(x)\cup\{x\}\ne N_A(b)$.
	Since $d_A(x)+1=d_A(b)$ and $x\in N_A(b)$,
	$N_A(x)\setminus N_A(b)\ne\emptyset$.
	Moreover, since $N_{A_i}(b)$ is a complete component
	of $G[A_i]$, $N_{A_i}(x)=N_{A_i}(b)\setminus\{x\}$.
	Thus $x$ has a neighbor in $N_A(x)\setminus N_A(b)$
	belonging to some $A_j$ with $j\ne i$.
	Since $x$ is weak, $d_{A_j}(x)=d_{A_i}(x)+1$.
	Choosing $\{x\}$ in \ref{rule:B} and applying \ref{rule:C}
	again gives $x$ one unit of weight.
	In either case, since $x$ represents only $b$ in $I$,
	its additional contribution to $b$ is at least $1\ge\beta$.
	The last assertion follows directly from
	Lemma~\ref{lem:representative-weight-b}.
\end{enumerate}
Combining Cases~\ref{case:color-weight-positive} and \ref{case:color-weight-nonfull}, we complete the proof.
\end{proof}
In particular, by Lemma~\ref{lem:tight-color}, we may take
\begin{equation*}
w_b=
\begin{cases}
	(k-e_b)\left((k-1-c)
	\left\lfloor\frac{d(b)}{k}\right\rfloor+\beta\right),
	& \text{if } e_b>0,\\[2pt]
	(k-1-c)d_A(b)+j\beta,
	& \text{if } e_b=0,
\end{cases}
\end{equation*}
where $j$ is the number of colors at $b$ that are not full when $e_b=0$. These bounds hold simultaneously for all $b\in I$, since each representative $x$ chosen in \ref{rule:B} satisfies $F(x)<2(k-1)$ and hence represents exactly one vertex of $I$. In the next section, we improve these bounds for certain vertices using the same weight transfers.
\section{Proof of Lemma~\ref{lem:common}}\label{sec:Proof of Lemma3.1}
By Lemma~\ref{lem:tight-color} and \eqref{eq:total-weight}, it suffices to find an independent set $I$ of $G[B]$ such that $\sum_{b\in I}w_b\ge\sum_{b\in B}(c-e_b-d_B(b))$. For each $b\in B$, let $w_b$ be a lower bound on the weight received by $b$ whenever $b\in I$, independent of the choice of $I$. Choose a uniformly random ordering of $B$ and include $b$ in $I$ if it precedes every vertex in $N_B(b)$. Clearly, $I$ is independent, and
\begin{equation*}
\Pr(b\in I)=\frac{1}{1+d_B(b)},\qquad\mathbb{E}\left(\sum_{b\in I}w_b\right)=\sum_{b\in B}\frac{w_b}{1+d_B(b)}.
\end{equation*}
Thus the expected contribution of $b$ to the right-hand side of \eqref{eq:total-weight} is
\begin{equation}\label{eq:expected-contribution}
	e_b+d_B(b)-c+\frac{w_b}{1+d_B(b)}=\frac{w_b-(1+d_B(b))(c-e_b-d_B(b))}{1+d_B(b)}.
\end{equation}
We first consider vertices with $e_b=0$, according to whether $d(b)<2k$ or $d(b)\ge2k$. In Lemma \ref{lem:common-ii}, we may modify the initial independent set $I$ to increase its expected weight. Any remaining deficit at a vertex is distributed among some of its neighbors in $G[B]$. We then show that the expected contribution of each receiving vertex is sufficient to cover all the deficits assigned to it.

Since
\begin{equation*}
P(j)=\left(j-\frac{c+1}{2}\right)^2+k(k-1-c)+\lambda-\frac{(c+1)^2}{4}
\end{equation*}
has minimum zero over the integers, we have
\begin{equation*}
0\le \frac{(c+1)^2}{4}-k(k-1-c)-\lambda=\min_{j\in\mathbb Z}\left(j-\frac{c+1}{2}\right)^2\le\frac14.
\end{equation*}
Consequently,
\begin{equation}\label{eq:polynomial-bounds1}
\frac{c(c+2)}{4}\le k(k-1-c)+\lambda\le\frac{(c+1)^2}{4}
\end{equation}
and
\begin{equation}\label{eq:polynomial-bounds2}
		P(j)\ge\left(j-\frac{c+1}{2}\right)^2-\frac14,\qquad 
		j-P(j)\le\frac{c+2}{2}-\left(j-\frac{c+2}{2}\right)^2\le\frac{c+2}{2}.
\end{equation}
We shall also use the following consequences of the assumptions on $G$. In Lemma \ref{lem:common-i}, if $|T(b)|\ge k$, then $|N(T(b))|\ge 2$. Indeed, since $G$ is connected and not complete, $N(T(b))\ne\emptyset$, and if $N(T(b))=\{x\}$, then $T(b)\cup\{x\}$ induces a complete end block of order at least $k+1$, a contradiction. In (ii), for every nonempty clique $X$ with $N[X]\ne V(G)$, the graph $G-N(X)$ is disconnected and has $G[X]$ as a complete component. Hence $|N(X)|\ge k-1$.
\subsection{Vertices with $d(b)<2k$ and $e_b=0$}\label{subsec:<2k0}
Fix a vertex $b\in B$ with $d(b)<2k$ and $e_b=0$. Then $d_{A_i}(b)=1$ for every $1\le i\le k$, and exactly $|T(b)\cap A|$ colors at $b$ are full. Since $\beta=1$, by Lemma~\ref{lem:tight-color}, we may take $w_b=k(k-c)-|T(b)\cap A|$. Consequently,
\begin{equation}\label{eq:small-degree-weight}
	w_b-(1+d_B(b))(c-d_B(b))=P(1+d_B(b))+k-\lambda-|T(b)\cap A|.
\end{equation}
Since $P(1+d_B(b))\ge 0$, we need only consider $|T(b)\cap A|\ge k-1$ in Lemma~\ref{lem:common-i} and $|T(b)\cap A|\ge 2$ in Lemma~\ref{lem:common-ii}. Let $C=\{v\in B:N_A(v)=N_A(b)\}$. For every $v\in C$, $k\le k\left\lfloor\frac{d(v)}k\right\rfloor
\le d_A(v)=k$ and hence $d(v)<2k$ and $e_v=0$. Each $x\in T(b)\cap A$ represents every vertex of $C$ and satisfies $F(x)=k-1$. By \eqref{eq:representative-F}, $C$ is a clique. Since $T(b)\cap B\subseteq C\subseteq N_B[b]$, we have $1+d_B(b)=|C|+|N_B(b)\setminus C|$. By Lemma~\ref{lem:exchange-c}, for every $v\in C$, $|N_B(v)\setminus C|=1+d_B(v)-|C|\le 1+d_B(b)-|C|=|N_B(b)\setminus C|$ and $T(v)\cap A=\emptyset$ for every
$v\in C\setminus T(b)$.

In Lemma~\ref{lem:common-ii}, suppose that $A=N_A(b)$. Then $|A|=k$, and since $d_A(v)\ge k$ for every $v\in B$, we have $B=C$.
Each part $A_i$ is a singleton and every vertex of $A$ represents $b$. By \eqref{eq:representative}, $G[A]$ is complete, and hence so is $G$, a contradiction. Thus $N[T(b)]=N[b]\ne V(G)$. By the assumption of Lemma~\ref{lem:common-ii},
\begin{equation}\label{eq:twin-neighborhood}
	k-1\le |N(T(b))|=1+d(b)-|T(b)|.
\end{equation}
Since $d(b)=k+d_B(b)$, we have
\begin{equation}\label{eq:full-color-bound}
	|T(b)\cap A|\le 2+d_B(b)-|T(b)\cap B|\le 1+d_B(b).
\end{equation}
In either case, $N_B(b)\setminus C\ne\emptyset$. Indeed, if $N_B(b)\subseteq C$, then $N[v]=C\cup N_A(b)$ for every $v\in C$. Thus $C=T(b)\cap B$ and $|N(T(b))|=k-|T(b)\cap A|$. In Lemma~\ref{lem:common-i}, $|T(b)|\ge 1+|T(b)\cap A|\ge k$ and $|N(T(b))|\le 1$, a contradiction. In Lemma~\ref{lem:common-ii}, \eqref{eq:twin-neighborhood} gives $|T(b)\cap A|\le 1$, also a contradiction.

\begin{enumerate}[label=\textbf{Case \arabic*.},
	ref=\arabic*,leftmargin=0pt,itemindent=*]
	\item\label{case:small-degree-1} $d_A(y)=k$ for some $y\in N_B(b)\setminus C$.
	
	Since $y\notin C$ and $d_A(y)=d_A(b)=k$, there exists $z\in N_A(b)\setminus N_A(y)$. Suppose that $z\in A_j$.
	Since $T(b)\cap A\subseteq N_A(y)$, we have $T(b)\cap A_j=\emptyset$. Suppose that $b\in I$ and let $U_z$ be the set of vertices of $I$ represented by $z$. For each $x\in T(b)\cap A_i$, replace $A_i$ and $A_j$ by $A_i'=(A_i\setminus\{x\})\cup\{y\}$ and $A_j'=A_j\cup\{x\}\cup(U_z\setminus\{b\})$. Since $N[x]=N[b]$, we have $d_{A_i}(x)=0$, $d_{A_j}(x)=1$ and $N(x)\cap(U_z\setminus\{b\})=\emptyset$. Moreover, $N_{A_i}(y)=\{x\}$. Thus $e(A_i')-e(A_i)=0$ and $e(A_j')-e(A_j)=1+\sum_{v\in U_z\setminus\{b\}}\left\lfloor{d(v)}/k\right\rfloor$. Since $\lfloor d(y)/k\rfloor=1$, Lemma~\ref{lem:extension-a} implies that the resulting partition is optimal. Consequently, $d_{A_i}(z)-1=d_{A_i'}(z)\ge d_{A_j'}(z)=d_{A_j}(z)+|U_z|$. Since this holds for each $i$ with $T(b)\cap A_i\ne\emptyset$, by \eqref{eq:representative},
	\begin{equation*}
		\sum_{i\ne j}\left\lceil\frac{d_{A_i}(z)-d_{A_j}(z)-|U_z|}{2}\right\rceil\ge |T(b)\cap A|
	\end{equation*}
	and $F(z)-(k-1)|U_z|\ge |T(b)\cap A|\ge 2$. By Lemma~\ref{lem:representative-weight-b}, the additional contribution of color $j$ at $b$ is at least $\min\{|T(b)\cap A|,1+c/2\}$. By \eqref{eq:small-degree-weight}, the expected contribution of $b$ is nonnegative if
	\begin{equation*}
		|T(b)\cap A|+\lambda+1-k-P(1+d_B(b))\le\min\left\{|T(b)\cap A|,1+\frac c2\right\}.
	\end{equation*}
	In Lemma~\ref{lem:common-i}, since $T(b)\cap A_j=\emptyset$, we have $|T(b)\cap A|\le k-1$, and hence the left-hand side is at most $\lambda<3/2$. In Lemma~\ref{lem:common-ii}, by \eqref{eq:polynomial-bounds1}, \eqref{eq:polynomial-bounds2} and \eqref{eq:full-color-bound}, we have
	\begin{equation*}
		|T(b)\cap A|-P(1+d_B(b))\le\min\{|T(b)\cap A|,1+d_B(b)-P(1+d_B(b))\}\le\min\left\{|T(b)\cap A|,1+\frac c2\right\}.
	\end{equation*}
	Hence the expected contribution of $b$ is nonnegative in either case.
	
	\item\label{case:small-degree-2} $d_A(y)>k$ for every $y\in N_B(b)\setminus C$.
	
	Let $y\in N_B(b)\setminus C$. If $d(y)<2k$, then $e_y=d_A(y)-k>0$. For each $x\in T(b)\cap A_i$, if $d_{A_i}(y)=1$, then $x$ is a weak saturated representative of $y$. By Lemma~\ref{lem:exchange-a}, $F(x)\ge k-1+e_y>k-1$, a contradiction. Consequently, if $d(y)<2k$, then 
	\begin{equation}\label{eq:neighbor-excess}
		e_y=\sum_{i=1}^k(d_{A_i}(y)-1)\ge |T(b)\cap A|.
	\end{equation}
	If $d(y)\ge 2k$, then no color at $y$ is full. Otherwise, suppose that color $i$ is full at $y$, and take $x\in T(b)\cap A$. Since $d(x)=d(b)<2k\le d(y)$, we have $x\notin T(y)$. As $xy\in E(G)$ and $N_{A_i}(y)\subseteq T(y)$, $x$ is adjacent to every vertex of $N_{A_i}(y)$. Thus $1\ge d_{A_i}(x)\ge d_{A_i}(y)=\left\lfloor{d(y)}/k\right\rfloor\ge2$, a contradiction. 
	
	In Lemma~\ref{lem:common-i}, if $d(y)<2k$ for some $y\in N_B(b)\setminus C$, then by \eqref{eq:neighbor-excess}, we obtain $k-1\le |T(b)\cap A|\le e_y\le k-1-d_B(y)\le k-2$, a contradiction. Thus $d(y)\ge 2k$ for every $y\in N_B(b)\setminus C$. Divide the deficit at $b$ equally among the edges from $b$ to $N_B(b)\setminus C$. If $|T(b)\cap A|=k$, then $d_B(b)\ge 2$, since otherwise $|T(b)|\ge k$ and $|N(T(b))|=1$. By \eqref{eq:small-degree-weight}, the share assigned to each edge is at most
	\begin{equation*}
		\frac{(\lambda-k+|T(b)\cap A|
			-P(1+d_B(b)))_+}
		{(1+d_B(b))|N_B(b)\setminus C|}\le
		\begin{cases}
			(\lambda-1)/2,
			& \text{if }|T(b)\cap A|=k-1,\\
			\lambda/3,
			& \text{if }|T(b)\cap A|=k,
		\end{cases}<\frac12.
	\end{equation*}
	
	We now consider Lemma~\ref{lem:common-ii}. The sets $C$ defined above are pairwise disjoint or equal, and $\{v\in C:T(v)\cap A\ne\emptyset\}=T(b)\cap B$. For each set $C$ arising in Case~\ref{case:small-degree-2}, suppose that the initial independent set contains a vertex $b\in C$ with $T(b)\cap A\ne\emptyset$. If $C\setminus T(b)\ne\emptyset$, let $v$ be its first vertex in the random ordering. Replace $b$ by $v$ if $v$ precedes every vertex in $N_B(v)\setminus C$. Since $C$ is a clique, $I\cap C=\{b\}$ before the replacement. By the replacement condition, no vertex in $N_B(v)\setminus C$ is initially selected. Thus $v$ is nonadjacent to every retained vertex. Moreover, two adjacent replacement vertices must belong to distinct sets $C$ and hence must each
	precede the other, a contradiction. Therefore, the resulting set is independent.
	
	For fixed $b\in T(b)\cap B$ and $v\in C\setminus T(b)$, put $S=(C\setminus(T(b)\cup\{v\}))\cup(N_B(v)\setminus C)$. Since $C$ is a clique and $|N_B(v)\setminus C|\le |N_B(b)\setminus C|$, we obtain $|N_B[b]\cup S|\le 1+d_B(b)+|N_B(v)\setminus C|\le 1+d_B(b)+|N_B(b)\setminus C|$ and $|S|\le |C\setminus T(b)|-1+|N_B(b)\setminus C|=d_B(b)-|T(b)\cap B|$. If $b$ is first in $N_B[b]\cup S$ and $v$ is first in $S\cup\{v\}$, then $b$ is replaced by $v$. Conditioned on the former event, the ordering of $S\cup\{v\}$ is uniform. Hence
	\begin{align*}
		\Pr(b\text{ is replaced by }v)
		&\ge\frac{1}{|N_B[b]\cup S|(1+|S|)}\\
		&\ge\frac{1}{
			(1+d_B(b)+|N_B(b)\setminus C|)
			(1+d_B(b)-|T(b)\cap B|)}.
	\end{align*}
	For fixed $b$, the replacement events for different $v\in C\setminus T(b)$ are disjoint. Since $w_v-w_b=|T(b)\cap A|$ and the initial expected contribution of each vertex in $C\setminus T(b)$ is nonnegative, the expected contribution of $C$ after the replacements is at least
	\begin{equation*}
		|T(b)\cap B|\biggl(
		\frac{P(1+d_B(b))+1-|T(b)\cap A|}{1+d_B(b)}
		+\frac{|C\setminus T(b)||T(b)\cap A|}
		{(1+d_B(b)+|N_B(b)\setminus C|)(1+d_B(b)-|T(b)\cap B|)}
		\biggr).
	\end{equation*}
	Divide the remaining deficit equally among the edges between $T(b)\cap B$ and $N_B(b)\setminus C$. The share assigned to each edge is at most
	\begin{equation}\label{eq:share-bound}
		\resizebox{0.9\linewidth}{!}{$\displaystyle
			\frac{1}{(1+d_B(b))|N_B(b)\setminus C|}
			\biggl(
			|T(b)\cap A|\biggl(
			1-\frac{(1+d_B(b))|C\setminus T(b)|}
			{(2+2d_B(b)-|C|)(1+d_B(b)-|T(b)\cap B|)}
			\biggr)-1-P(1+d_B(b))
			\biggr)_+.$}
	\end{equation}
	Suppose that $k\in\{4,5\}$ and $d_B(b)=1$. By \eqref{eq:full-color-bound} and $N_B(b)\setminus C\ne\emptyset$, we have $C=T(b)\cap B=\{b\}$ and $|T(b)\cap A|=2$. Let $y$ be the unique neighbor of $b$ in $B$. Since $d_A(y)>k$, the vertex $y$ cannot be a replacement vertex. If $d_B(y)\ge 2$, add $b$ to $I$ whenever neither $b$ nor $y$ is selected. Since $N_B(b)=\{y\}$, the resulting set remains independent. As the initial selection events of $b$ and $y$ are disjoint, the expected increase in weight is at least
	\begin{equation*}
		(k(k-c)-2)\left(1-\frac12-\frac{1}{1+d_B(y)}\right)\ge\frac{k-2}{6}.
	\end{equation*}
	Thus the share assigned to $by$ is at most $(1/2-(k-2)/6)_+\le 1/3$.
	
	If $d_B(y)=1$ and $d(y)<2k$, then $by$ is a component of $G[B]$. Select $b$ instead of $y$ whenever $y$ is selected. Since $e_y\ge |T(b)\cap A|=2$, the total contribution of $b$ and $y$ is at least $k(k-c)-2+2(1-c)+e_y\ge(k+2)(k-1-c)+4-k>0$ where $k-1-c=1/6$ and $2/7$ for $k=4$ and $5$, respectively. If $d_B(y)=1$ and $d(y)\ge 2k$, we retain the upper bound $1/2$ on the share assigned to $by$. We now give a general upper bound on \eqref{eq:share-bound}. Put $j=1+d_B(b)$ and $x=j-|T(b)\cap B|$. By \eqref{eq:full-color-bound}, we have $1\le |N_B(b)\setminus C|\le x\le j-1$ and $|T(b)\cap A|\le x+1$. Since $|C\setminus T(b)|=x-|N_B(b)\setminus C|$, dividing the expression inside the positive part in \eqref{eq:share-bound} by $|N_B(b)\setminus C|$ gives
	\begin{align*}
		\frac{|T(b)\cap A|(j+x)}
		{(j+|N_B(b)\setminus C|)x}
		-\frac{1+P(j)}{|N_B(b)\setminus C|}
		&\le
		\frac{(x+1)(j+x)}
		{(j+|N_B(b)\setminus C|)x}
		-\frac{1+P(j)}{|N_B(b)\setminus C|}\\
		&=
		1+\frac{|C\setminus T(b)|
			(x|N_B(b)\setminus C|-j)}
		{|N_B(b)\setminus C|x
			(j+|N_B(b)\setminus C|)}
		-\frac{P(j)}{|N_B(b)\setminus C|}.
	\end{align*}
	If the middle term is positive, then $|N_B(b)\setminus C|\ge 2$ and $|C\setminus T(b)|\le j-3$. Since $x<j$, we have
	\begin{equation*}
		\frac{|C\setminus T(b)|(x|N_B(b)\setminus C|-j)}{|N_B(b)\setminus C|x(j+|N_B(b)\setminus C|)}\le\frac{j-3}{j+|N_B(b)\setminus C|}\left(1-\frac{1}{|N_B(b)\setminus C|}\right)\le\frac{j-3}{j+3}.
	\end{equation*}
	Since $|N_B(b)\setminus C|\le j-1$ and $P(j)\ge 0$, the share assigned to each edge is at most \begin{equation}\label{eq:general-share-bound}
		\left(
		\max\left\{\frac1j,\frac2{j+3}\right\}
		-\frac{P(j)}{j(j-1)}
		\right)_+.
	\end{equation}
	We obtain a better bound if $d(y)<2k$ and $e_y\le 3$ for some $y\in N_B(b)\setminus C$. By \eqref{eq:neighbor-excess}, $|T(b)\cap A|\le 3$. If $|N_B(b)\setminus C|\ge 2$, then
	\begin{equation*}
		\frac{|T(b)\cap A|(j+x)}{(j+|N_B(b)\setminus C|)x}-\frac{1}{|N_B(b)\setminus C|}\le\frac{|T(b)\cap A|-1}{|N_B(b)\setminus C|}\le 1.
	\end{equation*}
	If $|N_B(b)\setminus C|=1$, then $x|N_B(b)\setminus C|-j=x-j<0$. Thus, by the preceding estimate, the share assigned to each edge in either case is at most 
	\begin{equation}\label{eq:small-excess-share}
		\left(\frac1j-\frac{P(j)}{j(j-1)}\right)_+.
	\end{equation} 
	The improved bounds for $j=2$ remain valid.
\end{enumerate}
\subsection{Vertices with $d(b)\ge 2k$ and $e_b=0$}\label{subsec:>2k0}
Fix a vertex $b\in B$ with $d(b)\ge 2k$ and $e_b=0$. Let $j$ be the number of colors at $b$ that are not full. By Lemma~\ref{lem:tight-color}, we may take $w_b=(k-1-c)d_A(b)+j\beta$. Put
\begin{equation}\label{eq:large-degree-deficit}
		D=(1+d_B(b))(c-d_B(b))-(k-1-c)d_A(b)=\lambda-(k-1-c)(d_A(b)-k)-P(1+d_B(b)).
\end{equation}
Then the expected contribution of $b$ in \eqref{eq:expected-contribution} is $(j\beta-D)/(1+d_B(b))$. We may therefore assume that $j\beta<D$. In Lemma~\ref{lem:common-i}, we have $D<3/2-3k/7<0$. In Lemma~\ref{lem:common-ii}, since $P(4)\ge 0$ and $\lambda=k-1$, we have $k-1-c\ge{3(k-5)}/{(k+4)}$. For $k\ge 9$,
\begin{equation*}
	k(k-1-c)-(k-1)\ge\frac{2k(k-9)+4}{k+4}>0.
\end{equation*}
Since $d_A(b)\ge 2k$, it follows from \eqref{eq:large-degree-deficit} that $D<0$. Thus we need only consider Lemma~\ref{lem:common-ii} with $4\le k\le 8$. Since $D>0$, we have $d_B(b)\le k-2$ and $\beta=\min\left\{1,{(k-d_B(b))}/{\lfloor d(b)/k\rfloor}\right\}$. By the choice of $c$,
\begin{equation*}
	k-1-c=\max_{1\le i<k}\frac{i(k-i)-k+1}{k+i}.
\end{equation*}
By direct calculation, for $4\le k\le 8$, we have $k-1-k(k-1-c)<3$. If $d(b)<3k$, then $\beta=1$, and hence
$j<D\le k-1-k(k-1-c)<3$. Suppose that $d(b)\ge 3k$. Since $0<D\le k-1-(k-1-c)(d_A(b)-k)$, direct calculation shows that $(k,d_A(b)/k)\in\{(4,3),(4,4),(4,5),(5,3)\}$. In each of these cases, $D\le 6k/d_A(b)$. If $d_B(b)\le k-3$, then $\beta\ge 3k/d_A(b)$, and hence $D\le 2\beta$. If $d_B(b)=k-2$, then $D=k-1-(k-1-c)(d_A(b)+k-1)>0$. This is possible only if $k=4$ and $d_A(b)=3k$, in which case $D=1/2<2\beta=4/3$. Thus $j\beta<D\le 2\beta$ whenever $d(b)\ge 3k$. Consequently,
\begin{equation}\label{eq:number-full-colors}
	k-j\ge
	\begin{cases}
		k-2,&\text{if }d(b)<3k,\\
		k-1,&\text{if }d(b)\ge 3k.
	\end{cases}
\end{equation}
\begin{enumerate}[label=\textbf{Case \arabic*.},ref=\arabic*,leftmargin=0pt,itemindent=*]
	\item\label{case:large-degree-1} Some weak representative $y$ of $b$ is nonadjacent to a vertex $z\in N_A(b)\setminus\{y\}$.
	
	Clearly, $y,z\notin T(b)$. Suppose that $b\in I$ and $z\in A_h$. Let $U_z$ be the set of vertices of $I$ represented by $z$. For each full color $i$ at $b$, take a vertex $x\in T(b)\cap A_i$ and interchange the colors of $x$ and $y$ in the original partition. Since $x$ and $y$ are adjacent weak representatives, the interchange preserves the number of internal edges. Hence the resulting partition is optimal.
	\begin{claim}\label{claim:interchange-representative}
		After the interchange, $z$ still represents every vertex of $U_z$.
	\end{claim}
	\begin{proof}
		Since both $x$ and $y$ are adjacent to $b$, the number of neighbors of $b$ in each part is unchanged. Thus $z$ still represents $b$. If $y\notin A_h$, then $A_h$ is unchanged, and hence $z$ still represents every vertex of $U_z$. Suppose that $y\in A_h$. Since $N[x]=N[b]$ and $I$ is independent, $N(x)\cap(U_z\setminus\{b\})=\emptyset$. Moreover, if $y$ has a neighbor in $U_z\setminus\{b\}$, then $y$ represents two vertices of $I$. By \eqref{eq:representative-F}, $F(y)\ge 2(k-1)$, contrary to $F(y)=k-1$. Thus $N(y)\cap(U_z\setminus\{b\})=\emptyset$. Consequently, the interchange does not change the number of neighbors in the part containing $z$ of any vertex of $U_z$. Hence $z$ still represents every vertex of $U_z$.
	\end{proof}
	Since $xz\in E(G)$ and $yz\notin E(G)$, the interchange decreases $d_{A_i}(z)$ by one. By Claim~\ref{claim:interchange-representative}, we may apply \eqref{eq:representative} to $z$ in the resulting partition.
	
	\begin{enumerate}[label=\textbf{Subcase \arabic{enumi}.\arabic*.},ref=\arabic{enumi}.\arabic*,leftmargin=0pt,itemindent=*]
		\item\label{subcase:large-degree-1-1}  $y\in A_h$. The interchange increases $d_{A_h}(z)$ by one. Thus $d_{A_i}(z)-1\ge d_{A_h}(z)+1+|U_z|$ and $d_{A_{i'}}(z)\ge d_{A_h}(z)+1+|U_z|$ for every $i'\ne i,h$. Since this holds for every full color $i$ at $b$, we have, for every $i\ne h$,
		\begin{equation*}
			d_{A_i}(z)-d_{A_h}(z)-|U_z|\ge
			\begin{cases}
				2,&\text{if color }i\text{ is full at }b,\\
				1,&\text{otherwise}.
			\end{cases}
		\end{equation*}
		By \eqref{eq:number-full-colors}, we have $F(z)-(k-1)|U_z|\ge 2k-j-1\ge k+1$ and 
		\begin{equation*}
			\sum_{i\ne h}\left\lceil\frac{d_{A_i}(z)-d_{A_h}(z)-|U_z|}{2}\right\rceil\ge\frac{F(z)-(k-1)|U_z|}{2}\ge\frac{k+1}{2}.
		\end{equation*} 
		By direct calculation, for $4\le k\le 8$, $D\le k-1-k(k-1-c)\le\min\left\{1+ c/2,{(k+1)}/{2}\right\}$. Thus, by Lemma~\ref{lem:representative-weight-b}, $z$ contributes an additional weight of at least $D$ to $b$.
		
		\item\label{subcase:large-degree-1-2} $y\notin A_h$. The interchange does not change $d_{A_h}(z)$. Thus $d_{A_i}(z)-d_{A_h}(z)-|U_z|\ge 1$ for every full color $i$ at $b$. Since $y$ and $z$ belong to distinct parts and neither of their colors is full at $b$, we have $j\ge 2$. By \eqref{eq:number-full-colors}, $d(b)<3k$ and $\beta=1$. Moreover, $F(z)-(k-1)|U_z|\ge k-j\ge 2$ and
		\begin{equation*}
			\sum_{i\ne h}\left\lceil\frac{d_{A_i}(z)-d_{A_h}(z)-|U_z|}{2}\right\rceil\ge k-j.
		\end{equation*}
		By Lemmas~\ref{lem:representative-weight-b} and~\ref{lem:tight-color}, the colors of $z$ and $y$ contribute additional weights of at least $\min\{1+c/2,k-j\}$ and $1$, respectively. Since $\min\left\{1+ c/2,k-j\right\}+1\ge 3>D$, these additional weights suffice.
	\end{enumerate}
	Hence the expected contribution of $b$ is nonnegative in both Subcases~\ref{subcase:large-degree-1-1} and \ref{subcase:large-degree-1-2}.
	
	\item\label{case:large-degree-2}  Every weak representative of $b$ is adjacent to all other vertices of $N_A(b)$.
	
	Let $W$ be the set of weak saturated representatives of $b$. Every neighbor of $b$ in a full color belongs to $W$. Put $Z=\bigcup_{y\in W}(N_B(y)\setminus N_B[b])$. For every weak representative $y\in A_i$ of $b$, we have $k(d_{A_i}(y)+1)-1=d_A(y)\ge d_A(b)-1$. For $y\in W$, by Lemma~\ref{lem:exchange-a}, we have $\left\lfloor{d(b)}/k\right\rfloor\le d_{A_i}(y)+1=\left\lfloor{d(y)}/k\right\rfloor\le\left\lfloor{d(b)}/k\right\rfloor$. Thus $d_A(y)=d_A(b)-1$ and $N_A(y)=N_A(b)\setminus\{y\}$, $d_B(y)\ge 1+d_B(b)$. It follows that $W$ is a clique. Since $N[v]=N[b]$ for every $v\in T(b)\cap B$, $W\cup(T(b)\cap B)$ is also a clique, and
	\begin{equation}\label{eq:large-clique-neighborhood}
		N(W\cup(T(b)\cap B))
		\subseteq (N_A(b)\setminus W)
		\cup Z\cup(N_B[b]\setminus T(b)).
	\end{equation}
	Suppose first that $|N(W\cup(T(b)\cap B))|<k-1$. By the assumption in Lemma~\ref{lem:common-ii}, $N[W\cup(T(b)\cap B)]=V(G)$. It follows from \eqref{eq:large-clique-neighborhood} that $A=N_A(b)$. Every vertex of $B$ has a neighbor in each color. In particular, it has a neighbor in a full color at $b$, all of whose vertices belong to $T(b)$.
	Thus $B=N_B[b]$. Since $d_B(y)\ge 1+d_B(b)=|B|$ for every $y\in W$, every vertex of $W\cup(T(b)\cap B)$ is adjacent to all other vertices of $G$.
	
	Since $G$ is not complete, $\binom n2-m>0$. Every missing edge of $G$ has both ends in $N(W\cup(T(b)\cap B))$. Label the vertices of this set by distinct residues modulo its cardinality. The missing edges whose ends have the same sum of labels modulo this cardinality form a matching. Thus there is a matching of $\mu$ missing edges such that $0<\binom n2-m\le |N(W\cup(T(b)\cap B))|\mu\le (k-2)\mu$. Since $n=d_A(b)+1+d_B(b)\ge 2k+1$ and $\mu\le(k-2)/2$, there is a balanced $k$-partition of $K_n$ in which the ends of each of these missing edges belong to the same part, with distinct edges assigned to distinct parts. Hence $f_k(G)\ge f_k(K_n)-\binom n2+m+\mu$. Consequently,
	\begin{align*}
		\Phi(G)
		&\ge\Phi(K_n)-2\left(\binom n2-m\right)+2k\mu\\
		&\ge\Phi(K_n)+4\mu\\
		&=P(1+d_B(b))-(k-1)
		+(k-1-c)(d_A(b)-k)+4\mu\\
		&=4\mu-D>0.
	\end{align*}
	We may therefore assume that $|N(W\cup(T(b)\cap B))|\ge k-1$. By \eqref{eq:large-clique-neighborhood}, we have $k-1\le |N_A(b)\setminus W|+|Z|+1+d_B(b)-|T(b)\cap B|$, which gives
	\begin{equation}\label{eq:remaining-representatives}
		|N_A(b)\setminus W|
		\ge k-2-d_B(b)+|T(b)\cap B|-|Z|.
	\end{equation}
	By \ref{rule:C}, each $z\in Z$ can send one unit of weight to a neighbor in $W$, since $N_{A_i}(y)\subseteq N_{A_i}(b)$ for every $y\in W\cap A_i$. If $|Z|\ge D$, these transfers suffice. Thus we may assume that $|Z|<D<3$. By Lemma~\ref{lem:representative-weight-b}, each $y\in N_A(b)\setminus W$ with $F(y)>k-1$
	contributes an additional weight of at least one to $b$. Every other vertex of $N_A(b)\setminus W$ is a weak representative that is not saturated. Since the weak representatives in each color form a clique, the transfers in \ref{rule:B} can be made together with the unit transfers to $W$.
	
	Let $y\in A_i$ be such a representative. Then $d_{A_i}(y)+1\ge\lfloor d(b)/k\rfloor$ and $d_B(y)=d(y)-k(d_{A_i}(y)+1)+1\ge k+1$. Since $N_A(b)\setminus\{y\}\subseteq N_A(y)$, for every $h\ne i$ we have $|N_{A_h}(y)\setminus N_A(b)|=d_{A_i}(y)+1-\left\lfloor{d(b)}/k\right\rfloor$. Since at most $|Z|$ vertices of $B$ have sent one unit of weight to $W$ and $y$ represents only $b$ in $I$, the additional weight received by $b$ from $y$ is at least
	\begin{align*}
		\frac{k-d_B(b)-|Z|}{d_{A_i}(y)+1}
		+\frac{d_{A_i}(y)+1-\lfloor d(b)/k\rfloor}
		{d_{A_i}(y)+1}
		&=
		1+\frac{k-d_B(b)-|Z|-\lfloor d(b)/k\rfloor}
		{d_{A_i}(y)+1}
		\\&\ge
		\min\left\{
		1,\frac{k-d_B(b)-|Z|}{\lfloor d(b)/k\rfloor}
		\right\}.
	\end{align*}
	Thus, by \eqref{eq:remaining-representatives}, the additional weight over $(k-1-c)d_A(b)$ is at least
	\begin{equation}\label{eq:additional-large-degree-weight}
		|Z|+
		(k-2-d_B(b)+|T(b)\cap B|-|Z|)_+
		\min\left\{
		1,\frac{k-d_B(b)-|Z|}{\lfloor d(b)/k\rfloor}
		\right\}.
	\end{equation}
	
	Suppose first that $d(b)\ge 3k$. If $d_B(b)=k-2$, then $k=4$, $d_A(b)=3k$ and $D=1/2$. Since $|Z|<D$, we have $Z=\emptyset$, and \eqref{eq:additional-large-degree-weight} is at least $2/3>D$. Suppose that $d_B(b)\le k-3$. If $d_A(b)=3k$, then $D\le 5/3$ and $|Z|\le 1$. Hence \eqref{eq:additional-large-degree-weight} is at least $\min\{2,1+2/3\}=5/3\ge D$. If $d_A(b)\ge 4k$, then $D\le 1$ and $Z=\emptyset$. Consequently, \eqref{eq:additional-large-degree-weight} is at least $6k/d_A(b)>D$. It remains to consider $d(b)<3k$. If $d_B(b)\le k-4$, then $k-d_B(b)-|Z|\ge 2$, and hence \eqref{eq:additional-large-degree-weight} is at least $k-2-d_B(b)+|T(b)\cap B|\ge 3>D$. Suppose that $d_B(b)\in\{k-3,k-2\}$. Since $|Z|\le 2$ and $\lfloor d(b)/k\rfloor=2$, direct calculation shows that
	\eqref{eq:additional-large-degree-weight} is at least $k-1-d_B(b)$. Moreover, if $|T(b)\cap B|\ge 2$, then it is at least $k-1-d_B(b)+1/2$. On the other hand,
	\begin{equation*}
		D=
		\begin{cases}
			2(k-2)-(3k-2)(k-1-c),
			&\text{if }d_B(b)=k-3,\\
			k-1-(3k-1)(k-1-c),
			&\text{if }d_B(b)=k-2.
		\end{cases}
	\end{equation*}
	By direct calculation, for $4\le k\le 8$, the additional weight is at least $D$ unless $T(b)\cap B=\{b\}$ and $(k,d_B(b))\in\{(4,1),(4,2),(5,2)\}$. In these three cases,
	\begin{equation}\label{eq:large-degree-exceptions}
		D-(k-1-d_B(b))
		=
		\begin{cases}
			1/3,&\text{if }(k,d_B(b))=(4,1),\\
			1/6,&\text{if }(k,d_B(b))=(4,2),\\
			2/7,&\text{if }(k,d_B(b))=(5,2).
		\end{cases}
	\end{equation}
	Thus we may take $w_b=(k-1-c)d_A(b)+\max\{j\beta,k-1-d_B(b)\}$. Divide the remaining deficit at $b$ equally
	among its incident edges in $G[B]$. By \eqref{eq:large-degree-exceptions}, the share assigned to each edge is at most ${(D-(k-1-d_B(b)))}/{(d_B(b)(1+d_B(b)))}\le1/6$.
	
	Finally, every $y\in N_B(b)$ is adjacent to both neighbors of $b$ in each of its $k-j$ full colors. If $d(y)<2k$, then $e_y=\sum_{i=1}^k(d_{A_i}(y)-1)\ge k-j\ge k-2\ge 2$. Suppose that $d(y)\ge 2k$ and $e_y=0$.
	If color $i$ is full at $y$, then $N_{A_i}(y)\subseteq T(y)\cap N_A(b)$. Hence $2\le\left\lfloor{d(y)}/k\right\rfloor=d_{A_i}(y)\le d_{A_i}(b)=2$. Thus $d_A(y)=d_A(b)=2k$. By Lemma~\ref{lem:exchange-c}, $T(y)=T(b)$, contrary to $T(b)\cap B=\{b\}$. Therefore, no color at $y$ is full.
\end{enumerate}
\subsection{Completing the proof}
Each edge used in Sections~\ref{subsec:<2k0} and~\ref{subsec:>2k0} is used in only one direction. A vertex $b$ to which a deficit is assigned satisfies either $d(b)<2k$ and $e_b\ge 2$, or $d(b)\ge 2k$ with $e_b>0$ or no full color at $b$. By Lemma~\ref{lem:tight-color}, we obtain $w_b\ge(k-e_b)
\left((k-1-c)\left\lfloor{d(b)}/k\right\rfloor+\beta\right)$. The same bound holds for every vertex $b\in B$
with $e_b>0$ to which no deficit is assigned.

Let $L\ge 0$ be such that each incident edge of $b$ in $G[B]$ contributes a deficit of at most $L$ to $b$. By \eqref{eq:eb}, $1\le 1+d_B(b)\le k-e_b\le k$. Then
\begin{align*}
	&\qquad(1+d_B(b))
	\left(e_b+d_B(b)-c
	+\frac{w_b}{1+d_B(b)}-Ld_B(b)\right)\\
	&\ge
	(1-L)(1+d_B(b))^2
	-(c+1-e_b-L)(1+d_B(b))+
	(k-e_b)
	\left((k-1-c)\left\lfloor\frac{d(b)}k\right\rfloor
	+\beta\right).
\end{align*}
Hence it suffices to show that
\begin{equation}\label{eq:quadratic-inequality}
	(1-L)(1+d_B(b))^2
	-(c+1-e_b-L)(1+d_B(b))+
	(k-e_b)
	\left((k-1-c)\left\lfloor\frac{d(b)}k\right\rfloor
	+\beta\right)\ge 0.
\end{equation}
If $d(b)<2k$, then $e_b>0$, and we may take $L=0$ when $e_b=1$. In Lemma~\ref{lem:common-i}, we may take $L=0$ if $d(b)<2k$ and $L=1/2$ if $d(b)\ge 2k$. In Lemma~\ref{lem:common-ii}, the bounds on $L$ follow from Sections~\ref{subsec:<2k0} and~\ref{subsec:>2k0}. We verify \eqref{eq:quadratic-inequality} separately for $d(b)<2k$ and $d(b)\ge 2k$.

\begin{enumerate}[label=\textbf{Case \arabic*.},ref=\arabic*,leftmargin=0pt,itemindent=*]
	
	\item\label{case:quadratic-small-k} $4\le k\le 10$.
	
	Suppose first that the condition of Lemma~\ref{lem:common-ii} holds. For $j\ge 3$, the bound in \eqref{eq:general-share-bound} is at most $1/3$. For $j=2$ and $k\ge 6$, since $P(3)\ge 0$,
	\begin{equation*}
		P(2)=(k+2)(k-1-c)-k+3\ge\frac{k^2-4k-7}{k+3}\ge\frac59.
	\end{equation*}
	Together with the improved bounds for $j=2$ in Section~\ref{subsec:<2k0}, this gives $L=1/3$, except that we take $L=1/2$ when $k\in\{4,5\}$, $d(b)\ge 2k$ and $d_B(b)=1$. If $d(b)<2k$ and $e_b=1$, we take $L=0$. If $d(b)<2k$ and $e_b\in\{2,3\}$, direct substitution of $j=2,3,4$ into \eqref{eq:small-excess-share} gives $L=7/24$ for $k=8$ and $L=1/4$ for $k\in\{9,10\}$, since $1/j\le 1/5$ for $j\ge 5$. All these positive bounds are greater than $1/6$, and hence also cover the shares in Section~\ref{subsec:>2k0}. By the choice of $c$, we have
	\begin{equation*}
		k-1-c=
		\begin{cases}
			\displaystyle\max_{1\le j<k}
			\frac{j(k-j)-1}{k+j+1/(k-3)},
			&\text{in Lemma~\ref{lem:common-i}},\\[6pt]
			\displaystyle\max_{1\le j<k}
			\frac{j(k-j)-k+1}{k+j},
			&\text{in Lemma~\ref{lem:common-ii}}.
		\end{cases}
	\end{equation*}
	In particular, $k-1-c\ge 1/6$. If $d(b)<2k$, then $\beta=1-e_b/(k-1)$. For $d(b)\ge 2k$, we show that it suffices to consider $2k\le d(b)<4k$. If $k-e_b-d_B(b)\le 2$, then $(k-1-c)\left\lfloor{d(b)}/k\right\rfloor+{(k-e_b-d_B(b))}/{\lfloor d(b)/k\rfloor}$ is nondecreasing in the integer $\lfloor d(b)/k\rfloor$
	for $\lfloor d(b)/k\rfloor\ge 3$.
	If $k-e_b-d_B(b)\ge 3$ and $d(b)\ge 3k$, then
	\begin{align*}
		\left(\left\lfloor\frac{d(b)}k\right\rfloor-2\right)
		(k-1-c)
		+\frac{k-e_b-d_B(b)}{\lfloor d(b)/k\rfloor}
		&\ge
		\frac{\lfloor d(b)/k\rfloor-2}{6}
		+\frac{3}{\lfloor d(b)/k\rfloor}\\
		&=
		1+\frac{(\lfloor d(b)/k\rfloor-4)^2+2}
		{6\lfloor d(b)/k\rfloor}>1.
	\end{align*}
	Since $(k-1-c)\left\lfloor{d(b)}/k\right\rfloor+1-{e_b}/{(k-1)}$ is increasing in $\lfloor d(b)/k\rfloor$,
	it suffices to consider $\lfloor d(b)/k\rfloor\in\{2,3\}$. Substituting the corresponding values of $c$ and $L$ into \eqref{eq:quadratic-inequality} for $4\le k\le10$, $0\le e_b\le k-1$, $0\le d_B(b)\le k-1-e_b$ and $\lfloor d(b)/k\rfloor\in\{1,2,3\}$, with $e_b>0$ when $d(b)<2k$, we find that the left-hand side is at least $6/7$ in Lemma~\ref{lem:common-i} and is nonnegative in Lemma~\ref{lem:common-ii}. Hence \eqref{eq:quadratic-inequality} holds.
	
	\item\label{case:quadratic-large-k} $k\ge 11$.
	
	We first determine the bounds on $L$ in Lemma~\ref{lem:common-ii}. We shall use
	\begin{equation}\label{eq:large-k-bounds}
		\frac{c+1}{2}>(\sqrt2-1)k,
		\qquad
		k-1-c\ge\frac{k}{9},
		\qquad
		\frac{5(c+1)-4k}{2}>\frac{7k}{100}+\frac{25}{16}.
	\end{equation}
	The first inequality follows from the choice of $c$. By \eqref{eq:polynomial-bounds1}, \eqref{eq:polynomial-bounds2} and $\lambda=k-1$, we have $3k-\sqrt{8k^2+4k-3}\le k-1-c\le 3k-2\sqrt{2k^2+k-1}$. Since $3k-\sqrt{8k^2+4k-3}>(3-2\sqrt2)k-1/{\sqrt2}\ge{k}/{9}$ for $k\ge12$, and $k-1-c=5/4$ for $k=11$, the second inequality in \eqref{eq:large-k-bounds} holds. Moreover, for $k\ge11$,
	$2\sqrt{2k^2+k-1}>2\sqrt2k+5/8$, and
	\begin{equation*}
		\frac{5(c+1)-4k}{2}>(5\sqrt2-7)k+\frac{25}{16}>\frac{7k}{100}+\frac{25}{16}.
	\end{equation*}
	For every $j\ge2$, we have
	\begin{equation*}
		\frac1j-\frac{P(j)}{j(j-1)}
		\le\frac2c,\qquad
		\frac2{j+3}-\frac{P(j)}{j(j-1)}
		\le\frac4{c+5}.
	\end{equation*}
	Indeed, if $j<c/2$, then
	\begin{equation*}
		\frac{(j-1)(c-2j)}{c}\le\frac c2-j\le P(j),
	\end{equation*}
	and if $j<(c-1)/2$, then
	\begin{equation*}
		\frac{2j(j-1)(c-1-2j)}{(j+3)(c+5)}\le c-1-2j\le P(j),
	\end{equation*}
	In the remaining cases, $P(j)\ge0$ suffices. Since $c>7$, by \eqref{eq:general-share-bound} and \eqref{eq:small-excess-share}, we may take $L=2/c$ if $d(b)<2k$ and $e_b\in\{2,3\}$, and $L=4/(c+5)$ in the other cases with positive deficits assigned to $b$.
	
	\begin{enumerate}[label=\textbf{Subcase \arabic{enumi}.\arabic*.},ref=\arabic{enumi}.\arabic*,leftmargin=0pt,itemindent=*]
		
		\item\label{subcase:quadratic-large-k-small-degree} $d(b)<2k$. Take an integer $j$ with $P(j)=0$ in Lemma~\ref{lem:common-ii}. Since $P(j)\ge0$ and $\lambda<k-1$ in Lemma~\ref{lem:common-i}, the value of $k-1-c$ in Lemma~\ref{lem:common-i} is larger than that in Lemma~\ref{lem:common-ii}. The left-hand side of \eqref{eq:quadratic-inequality} is increasing in $k-1-c$ and nonincreasing in $L$. Since $L=0$ in Lemma~\ref{lem:common-i}, it suffices to consider Lemma~\ref{lem:common-ii}. Here $\beta=1-e_b/(k-1)$. If $e_b=1$, then $L=0$ and the left-hand side of \eqref{eq:quadratic-inequality} equals
		\begin{equation*}
			P(1+d_B(b))+d_B(b)-(k-1-c)\ge\frac{c+1}{2}-(k-1-c)-\frac32>0,
		\end{equation*}
		by \eqref{eq:polynomial-bounds1}, \eqref{eq:polynomial-bounds2} and \eqref{eq:large-k-bounds}. If $e_b=2$, then $L=2/c$, and the left-hand side of \eqref{eq:quadratic-inequality} equals
		\begin{align*}
			&P(1+d_B(b))+2d_B(b)-1
			-2(k-1-c)+\frac2{k-1}-\frac{2d_B(b)(1+d_B(b))}{c}\\
			&\quad\ge
			\left(1-\frac2c\right)P(1+d_B(b))
			+\frac{5(c+1)-4k}{2}-\frac52+\frac2{k-1}>0.
		\end{align*}
		The first inequality follows from \eqref{eq:polynomial-bounds1} and \eqref{eq:polynomial-bounds2}, and the last follows from \eqref{eq:large-k-bounds} and the fact that $7k/100+2/(k-1)$ is increasing for $k\ge11$.
		
		Suppose that $e_b\ge3$. We may assume that $c+1-e_b-L>0$, since otherwise \eqref{eq:quadratic-inequality} holds immediately. Completing the square in $1+d_B(b)$, it suffices to prove that
		\begin{equation*}
			H(e_b):=(k-e_b)\left(k-c-\frac{e_b}{k-1}\right)-\frac{(c+1-e_b-L)^2}{4(1-L)}\ge0.
		\end{equation*}
		For $e_b\ge4$, we take $L=4/(c+5)$. Since $1/(k-1)<1/(4(1-L))$, the function $H$ is concave on $[4,c+1-L]$.
		Moreover, $c+1-L<k-1$, and hence $H(c+1-L)\ge0$. It remains to consider $e_b=3,4$ with their corresponding values of $L$. By \eqref{eq:polynomial-bounds1} and \eqref{eq:polynomial-bounds2}, direct calculation gives
		\begin{equation*}
			H(e_b)\ge\frac34+e_b\left(\frac{c+1}{2}-(k-1-c)-2\right)-\frac{e_b^2}{4}-\frac{L(c-e_b)^2}{4(1-L)}.
		\end{equation*}
		Taking $L=2/c$ for $e_b=3$ and $L=4/(c+5)$ for $e_b=4$, we obtain
		\begin{equation*}
			H(3)\ge c+1-3(k-1-c)-\frac{11}{2}>0,
		\end{equation*}
		and
		\begin{equation*}
			H(4)\ge c+1-4(k-1-c)-\frac54-\frac{25}{c+1}>0,
		\end{equation*}
		 Thus \eqref{eq:quadratic-inequality} holds when $d(b)<2k$.
		
		\item\label{subcase:quadratic-large-k-large-degree} $d(b)\ge2k$. In both Lemma~\ref{lem:common-i} and Lemma~\ref{lem:common-ii}, we have $k-1-c\ge3/7$. Consequently,
		\begin{equation*}
			\left(\left\lfloor\frac{d(b)}k\right\rfloor-2\right)(k-1-c)+\frac1{\lfloor d(b)/k\rfloor}\ge\frac12.
		\end{equation*}
		Since $k-e_b-d_B(b)\ge1$, it follows that
		\begin{equation*}
			(k-1-c)\left\lfloor\frac{d(b)}k\right\rfloor
			+\beta
			\ge
			2(k-1-c)+
			\min\left\{\frac12,1-\frac{e_b}{k-1}\right\}.
		\end{equation*}
		We may assume that $c+1-e_b-L>0$. Completing the square in $1+d_B(b)$, it suffices to prove that
		\begin{equation*}
			K(e_b):=2(k-e_b)(k-1-c)+(k-e_b)\min\left\{\frac12,1-\frac{e_b}{k-1}\right\}-\frac{(c+1-e_b-L)^2}{4(1-L)}
			\ge0.
		\end{equation*}
		Since $k-1\ge4(1-L)$, each of the two quadratic functions defining $K$ is concave. Thus $K$ is concave on $[0,\min\{k-1,c+1-L\}]$. At the right endpoint, the inequality follows from $k-1-c\ge3/7$ and $L\le1/2$. It remains to prove that $K(0)\ge0$. In Lemma~\ref{lem:common-i}, taking $L=1/2$, we have
		\begin{equation*}
			2K(0)=4k(k-1-c)+k-\left(c+\frac12\right)^2\ge2k-(k-1-c)-4\lambda-\frac54>0,
		\end{equation*}
		by \eqref{eq:polynomial-bounds1}, \eqref{eq:polynomial-bounds2} and $\lambda<3/2$. In Lemma~\ref{lem:common-ii}, take $L=4/(c+5)$.
		By \eqref{eq:large-k-bounds}, $c+1\le8k/9$. Consequently,
		\begin{equation*}
			K(0)\ge2k(k-1-c)+\frac k2-\frac{(c+1)^2}{4}-\frac{c^2}{c+1}\ge\frac{2k^2}{81}-\frac{7k}{18}+2-\frac1{c+1}>0.
		\end{equation*}
		Thus \eqref{eq:quadratic-inequality} also holds when $d(b)\ge2k$. \end{enumerate}
	
	Combining Subcases~\ref{subcase:quadratic-large-k-small-degree}
	and \ref{subcase:quadratic-large-k-large-degree},
	we obtain \eqref{eq:quadratic-inequality} for $k\ge11$.
	
\end{enumerate}

Combining Cases~\ref{case:quadratic-small-k} and \ref{case:quadratic-large-k}, we conclude that \eqref{eq:quadratic-inequality} holds for every $k\ge4$. By \eqref{eq:quadratic-inequality}, all deficits in Sections~\ref{subsec:<2k0} and~\ref{subsec:>2k0} are covered by the contributions of the vertices to which they are assigned. The single-edge components treated separately in Section~\ref{subsec:<2k0} have positive total contribution. Hence, taking expectations in \eqref{eq:total-weight}, we obtain
\begin{equation*}
	\Phi(G)+(2-\lambda)D_k(G)\ge\sum_{b\in B}(e_b+d_B(b)-c)+\mathbb{E}\left(\sum_{b\in I}w_b\right)\ge0.
\end{equation*}
This completes the proof.
\section*{Declaration on the use of AI}
The authors used AI to assist in discussing proof strategies, checking proofs, and improving exposition, and take full responsibility for the results presented in this manuscript.


\begin{thebibliography}{99}
	
\bibitem{Alon1996}
N. Alon,
\newblock Bipartite subgraphs,
\newblock \emph{Combinatorica} \textbf{16} (1996), 301--311.

\bibitem{AlonBollobasKrivelevichSudakov2003}
N. Alon, B. Bollob\'as, M. Krivelevich and B. Sudakov,
\newblock Maximum cuts and judicious partitions in graphs
without short cycles,
\newblock \emph{J. Combin. Theory Ser. B}
\textbf{88} (2003), 329--346.

\bibitem{AlonHalperin1998}
N. Alon and E. Halperin,
\newblock Bipartite subgraphs of integer weighted graphs,
\newblock \emph{Discrete Math.}
\textbf{181} (1998), 19--29.

\bibitem{BollobasScott1993}
B. Bollob\'as and A. D. Scott,
\newblock Judicious partitions of graphs,
\newblock \emph{Period. Math. Hungar.}
\textbf{26} (1993), 125--137.

\bibitem{BollobasScott1999}
B. Bollob\'as and A. D. Scott,
\newblock Exact bounds for judicious partitions of graphs,
\newblock \emph{Combinatorica}
\textbf{19} (1999), 473--486.

\bibitem{BollobasScott2002MaxCut}
B. Bollob\'as and A. D. Scott,
\newblock Better bounds for Max Cut,
\newblock in: B. Bollob\'as (ed.),
\emph{Contemporary Combinatorics},
Bolyai Soc. Math. Stud., vol.~10,
J\'anos Bolyai Math. Soc.,
Budapest, 2002, pp.~185--246.

\bibitem{BollobasScott2002Problems}
B. Bollob\'as and A. D. Scott,
\newblock Problems and results on judicious partitions,
\newblock \emph{Random Struct. Alg.}
\textbf{21} (2002), 414--430.

\bibitem{BollobasScott2004}
B. Bollob\'as and A. D. Scott,
\newblock Judicious partitions of bounded-degree graphs,
\newblock \emph{J. Graph Theory}
\textbf{46} (2004), 131--143.

\bibitem{BollobasScott2010}
B. Bollob\'as and A. D. Scott,
\newblock Max $k$-cut and judicious $k$-partitions,
\newblock \emph{Discrete Math.}
\textbf{310} (2010), 2126--2139.

\bibitem{Edwards1973}
C. S. Edwards,
\newblock Some extremal properties of bipartite subgraphs,
\newblock \emph{Canad. J. Math.}
\textbf{25} (1973), 475--485.

\bibitem{Edwards1975}
C. S. Edwards,
\newblock An improved lower bound for the number of edges
in a largest bipartite subgraph,
\newblock \emph{Proceedings of the 2nd Czechoslovak
	Symposium on Graph Theory}, 1975, pp. 167--181.

\bibitem{Erdos1995}
P. Erd\H{o}s,
\newblock Some recent problems in combinatorics
and graph theory,
\newblock \emph{Proceedings of the 26th Southeastern
	International Conference on Graph Theory,
	Combinatorics and Computing},
Boca Raton, 1995, Congressus Numerantium.

\bibitem{ErdosGyarfasKohayakawa1997}
P. Erd\H{o}s, A. Gy\'arf\'as and Y. Kohayakawa,
\newblock The size of the largest bipartite subgraphs,
\newblock \emph{Discrete Math.}
\textbf{177} (1997), 267--271.

\bibitem{FanHouZeng2014}
G. Fan, J. Hou and Q. Zeng,
\newblock A bound for judicious $k$-partitions of graphs,
\newblock \emph{Discrete Appl. Math.}
\textbf{179} (2014), 86--99.

\bibitem{HouZeng2017}
J. Hou and Q. Zeng,
\newblock On a problem of judicious $k$-partitions of graphs,
\newblock \emph{J. Graph Theory}
\textbf{85} (2017), 619--643.

\bibitem{LeeLohSudakov2013}
C. Lee, P.-S. Loh and B. Sudakov,
\newblock Bisections of graphs,
\newblock \emph{J. Combin. Theory Ser. B}
\textbf{103} (2013), 599--629.

\bibitem{Locke1982}
S. C. Locke,
\newblock Maximum $k$-colorable subgraphs,
\newblock \emph{J. Graph Theory}
\textbf{6} (1982), 123--132.

\bibitem{MaYenYu2010}
J. Ma, P.-L. Yen and X. Yu,
\newblock On several partitioning problems
of Bollob\'as and Scott,
\newblock \emph{J. Combin. Theory Ser. B}
\textbf{100} (2010), 631--649.

\bibitem{MaYu2016}
J. Ma and X. Yu,
\newblock On judicious bipartitions of graphs,
\newblock \emph{Combinatorica}
\textbf{36} (2016), 537--556.

\bibitem{NgocTuza1993}
Nguyen van Ngoc and Z. Tuza,
\newblock Linear-time approximation algorithms
for the max cut problem,
\newblock \emph{Combin. Probab. Comput.}
\textbf{2} (1993), 201--210.

\bibitem{Scott2005}
A. D. Scott,
\newblock Judicious partitions and related problems,
\newblock in: B. S. Webb (ed.),
\emph{Surveys in Combinatorics 2005},
London Math. Soc. Lecture Note Ser., vol.~327,
Cambridge University Press,
Cambridge, 2005, pp.~95--118.

\bibitem{XuYu2009}
B. Xu and X. Yu,
\newblock Judicious $k$-partitions of graphs,
\newblock \emph{J. Combin. Theory Ser. B}
\textbf{99} (2009), 324--337.

\bibitem{XuYu2011}
B. Xu and X. Yu,
\newblock Better bounds for $k$-partitions of graphs,
\newblock \emph{Combin. Probab. Comput.}
\textbf{20} (2011), 631--640.

\end{thebibliography}
\end{document}